\documentclass[11pt,reqno]{amsart}
\usepackage{a4wide}
\usepackage{amssymb,enumerate}
\usepackage{esint}
\usepackage{mathtools}
\usepackage[hidelinks]{hyperref}
\usepackage{xcolor}

\theoremstyle{plain}
\newtheorem{theorem}{Theorem}[section]
\newtheorem{lemma}[theorem]{Lemma}
\newtheorem{proposition}[theorem]{Proposition}

\theoremstyle{remark}
\newtheorem*{remark*}{Remark}

\numberwithin{equation}{section}

\newcommand{\R}{{\mathbb R}}
\newcommand{\bS}{\mathbb{S}}
\newcommand{\E}{{\mathbb E}}

\newcommand{\al}{\alpha}
\newcommand{\be}{\beta}
\newcommand{\ga}{\gamma}
\newcommand{\de}{\delta}
\newcommand{\e}{\varepsilon}
\newcommand{\ep}{\epsilon}
\newcommand{\ze}{\zeta}
\newcommand{\la}{\lambda}
\newcommand{\si}{\sigma}
\newcommand{\om}{\omega}
\newcommand{\Si}{\Sigma}
\newcommand{\Ph}{\Phi}
\newcommand{\De}{\Delta}

\newcommand{\cA}{\mathcal A}
\newcommand{\cV}{\mathcal V}
\newcommand{\G}{\mathcal G}
\newcommand{\J}{\mathcal J}

\newcommand{\ti}{\times}
\newcommand{\pa}{\partial}
\newcommand{\qu}{\quad}
\newcommand{\ra}{\rightarrow}
\newcommand{\ee}{\mathrm e}

\newcommand{\dv}{\operatorname{div}}
\newcommand{\tr}{\operatorname{tr}}
\newcommand{\loc}{\mathrm{loc}}
\newcommand{\N}{\dv_{\!\mu}}
\newcommand{\ang}{\nabla_{\!\bS}}
\newcommand{\divg}{\dv_{\!\bS}g}

\newcommand{\fr}{\frac}
\newcommand{\norm}[1]{\left\lVert#1\right\rVert}
\newcommand{\arx}[1]{\href{https://arxiv.org/abs/#1}{arXiv:#1}}

\title[Sharp estimates for $p$-Poisson equations]{Sharp gradient estimates for the $p$-Poisson equation in dimensions three and four}
\author[Taehun Lee]{Taehun Lee}
\address{Department of Mathematics, Konkuk University, 120 Neungdong-ro, Gwangjin-gu, Seoul 05029, Republic of Korea}
\email{taehun@konkuk.ac.kr}



\hypersetup{pdftitle={Sharp gradient estimates for the p-Poisson equation in dimensions three and four},pdfauthor={Taehun Lee}}

\begin{document}

\begin{abstract}
For $p>2$, we prove the optimal interior $C^{1,1/(p-1)}$ estimate for weak solutions of the $p$-Poisson equation with bounded right hand side in dimensions three and four, without computer verification.
Moreover, if $u$ is $p$-harmonic, we obtain a H\"older estimate for $Du$ with an exponent strictly greater than $1/(p-1)$.
Both estimates follow from a Liouville theorem for $p$-harmonic functions with globally H\"older continuous gradients.
We prove this theorem by a three-point maximum principle for $p\ge4$ and an energy estimate on $\R\ti\bS^3$ for $2<p\le4$.
\end{abstract}

\maketitle

\section{Introduction}\label{intro}

Throughout this paper we assume that $p>2$ and write $p'=p/(p-1)$.
The $C^{p'}$-regularity conjecture asserts that weak solutions of the $p$-Poisson equation with bounded right hand side belong to $C^{1,p'-1}_{\loc}$.
Computer-assisted proofs of the conjecture for all $n\ge2$ were given in~\cite{LO} and~\cite{Hex}.
Here we give a proof in dimensions three and four that does not rely on computer verification.

\begin{theorem}\label{thm}
Let $n\in\{3,4\}$ and $p>2$.
Suppose that $u\in W^{1,p}(B_1)$ is a weak solution of
\begin{align*}
-\De_p u\coloneqq -\dv\bigl(|Du|^{p-2}Du\bigr)=f \qu \text{in }B_1
\end{align*}
with $f\in L^\infty(B_1)$.
Then
\begin{align}\label{est}
[Du]_{C^{0,1/(p-1)}(B_{1/2})}
 \le C\bigl(\norm{Du}_{L^p(B_1)}
 +\norm{f}_{L^\infty(B_1)}^{1/(p-1)}\bigr),
\end{align}
where $C$ depends only on $n$ and $p$.
\end{theorem}

The example $u(x)=|x|^{p'}$ shows that the exponent $1/(p-1)$ in \eqref{est} is optimal even for a nonzero constant $f$.

Ara\'ujo, Teixeira, and Urbano~\cite{ATU} proved the conjecture in the plane.
In higher dimensions, they showed that it suffices to establish a uniform interior H\"older estimate for the gradients of $p$-harmonic functions with an exponent greater than $1/(p-1)$~\cite{ATU2}.
The converse was proved by Ma, Wang, and Zhu~\cite{gap}.
For each $n\ge3$, the conjecture was proved by Lee and Lee~\cite{LL} for $p$ sufficiently close to two and by Ma, Wang, and Zhu~\cite{MWZ} for sufficiently large $p$.

If $f=0$, the proof of Theorem~\ref{thm} gives \eqref{est} with the larger H\"older exponent
\begin{align}\label{alpha}
 \al\coloneqq \fr{1+c_*\min\{p-2,1\}}{p-1}>\fr{1}{p-1}
\end{align}
for some absolute constant $0<c_*<1$.

\begin{theorem}[Liouville theorem]\label{growth}
Let $\al$ be as in \eqref{alpha}.
Suppose that $u$ is an entire $p$-harmonic function in dimension three or four satisfying
\begin{align*}
 \sup_{B_R}|u|=O(R^{1+\al}) \qu \text{as }R\ra\infty.
\end{align*}
Then $u$ is affine.
In particular, since $p'<1+\al$, the same conclusion holds if $\sup_{B_R}|u|=O(R^{p'})$.
\end{theorem}

The exponent in \eqref{alpha} has the same form as in~\cite{LO} and~\cite{Hex}.
For the corresponding Liouville theorem in arbitrary dimension, see Lee and Oh~\cite{LO}.

\subsection*{Method of proof}

It suffices to prove the two theorems for $n=4$.
Indeed, when $n=3$, we may extend $u$ and $f$ by making them independent of $x_4$.
This preserves the equation and the growth condition, and the $L^p$ norm of the extended gradient on $B_1$ is at most $2^{1/p}$ times its original norm.

The following proposition implies both theorems.

\begin{proposition}\label{liou}
Let $\al$ be as in \eqref{alpha}.
If $u$ is $p$-harmonic in $\R^4$ and
\begin{align}\label{rig}
[Du]_{C^{0,\be}(\R^4)}<\infty \qu \text{for some }0<\be\le\al,
\end{align}
then $u$ is affine.
\end{proposition}

We prove Proposition~\ref{liou} by a three-point argument for $p\ge4$ and by an energy estimate on a cylinder for $2<p\le4$.

The arguments in~\cite{LO} and~\cite[\S\S 4--8]{Hex} use Gaussian averages and a two-point maximum principle.
For instance, Lee and Oh~\cite[(4.4)]{LO} maximize a quantity of the form
\begin{align*}
\fr{\sqrt{|Du(x)|\,|Du(y)|}}{|y-x|^\be}
\left(\fr{|\theta(x)-\theta(y)|}{2}\right)^\kappa
\mathcal B\left(\theta(x),\theta(y),\fr{y-x}{|y-x|}\right),
\end{align*}
where $\theta=Du/|Du|$ at noncritical points, $\kappa>\be$, and $\mathcal B$ is a bounded positive function.
Since this quantity involves $Du$, the second variation contains third derivatives of $u$.
By taking averages and using the differentiated equation, Lee and Oh eliminate these derivatives and obtain a quadratic polynomial in the entries of $D^2u(x)$ and $D^2u(y)$~\cite[Lemma~4.2]{LO}.
The resulting matrix inequalities are verified by interval arithmetic~\cite[Lemmas~5.5 and~6.4 and Appendix~A]{LO}.

For $p\ge4$, we use differences of $u$ in place of $Du$.
Since $D^2u$ enters the second variation linearly, we can eliminate the second derivatives by averaging and using the equation itself.

To see why a third point is needed, suppose that $u$ is a counterexample to Proposition~\ref{liou}, normalized so that $[Du]_{C^{0,\be}(\R^4)}=1$.
Observe that adding a linear function to $u$ leaves the seminorm unchanged, whereas it can make $u(y)-u(x)$ arbitrarily large for fixed $x\ne y$.
On the other hand, subtracting a linear function need not preserve $p$-harmonicity.
We therefore compare the values of $u$ at the endpoints of a segment with its value at an interior point.

For $x\ne y$ and $0<t<1$, set $z=(1-t)x+ty$.
By Lemma~\ref{lem:positive-triple}, after changing the sign of $u$ if necessary, we can choose $x,y,t$ so that
\begin{align*}
A_x\coloneqq u(x)-u(z)>0 \qu \text{and} \qu A_y\coloneqq u(y)-u(z)>0.
\end{align*}
Thus $u$ attains its minimum on the segment at an interior point, which need not be $z$.
Since the derivative in the direction $(y-x)/|y-x|$ vanishes at this point, its absolute value is bounded by $|y-x|^\be$ on the whole segment.
Integrating from $z$ to each endpoint, we obtain
\begin{align*}
 A_x\le t|y-x|^{1+\be} \qu \text{and} \qu A_y\le(1-t)|y-x|^{1+\be}.
\end{align*}

We normalize $A_x$ and $A_y$ by $|x-z|^{1+\be}$ and $|y-z|^{1+\be}$, respectively.
This leads us to consider the geometric mean
\begin{align}\label{eq:product}
 \left(\fr{A_x}{|x-z|^{1+\be}}\,
       \fr{A_y}{|y-z|^{1+\be}}\right)^{1/2}
 =\fr{\sqrt{A_xA_y}}{[t(1-t)]^{(1+\be)/2}|y-x|^{1+\be}}.
\end{align}
In order to keep a maximizing sequence away from the endpoints, we would like the quotient in \eqref{eq:product} to tend to zero as $t\ra0$ or $t\ra1$.
As $t\ra0$, however, the estimates for $A_x$ and $A_y$ give a factor of $t^{1/2}$ in the numerator, whereas the denominator contains $t^{(1+\be)/2}$. Thus we obtain only $O(t^{-\be/2})$ for the quotient.
To gain a power of $t$, we also use the harmonic mean, which is comparable to the smaller of its two arguments.

Let $G$ and $H$ denote the geometric and harmonic means of two positive numbers $a_x$ and $a_y$, respectively.
For $0<\mu<1$, we wish to use $N=G^{1-\mu}H^\mu$ while retaining the simple first variation of $G$.
Indeed, since $1/H=1/(2a_x)+1/(2a_y)$, we have
\begin{align*}
 d\log N
 &=(1-\mu)\,d\log G+\mu\,d\log H\\
 &=\sum_{i\in\{x,y\}}\fr{(1-\mu)\,da_i+\mu\,dH}{2a_i}.
\end{align*}
In view of the last expression, it is natural to choose $a_x$ and $a_y$ so that
\begin{align*}
 A_i=(1-\mu)a_i+\mu H \qu \text{for }i=x,y
\end{align*}
as in Lemma~\ref{lem:mean}.
Then the numerators are precisely $dA_x$ and $dA_y$, so that we can compute the first variation without differentiating $a_x$ and $a_y$ separately.

For this fixed $u$, we take the supremum of
\begin{align*}
 W(u,x,y,t)=\fr{N(A_x,A_y)}{\Ph(t)|y-x|^{1+\be}}
\end{align*}
over all triples $(x,y,t)$ with $x\ne y$, $0<t<1$ and $A_x,A_y>0$.
Here $\Ph$ is a positive function satisfying $\Ph(t)=\Ph(1-t)\asymp[t(1-t)]^{(1+\be)/2}$.
Combining the estimates for $A_x$ and $A_y$ with $a_i\le A_i/(1-\mu)$ and $H\le2a_x$, we obtain, for $t\le1/2$,
\begin{align*}
N\le Ct^{(1+\mu)/2}|y-x|^{1+\be} \qu \text{and} \qu W\le Ct^{(\mu-\be)/2}.
\end{align*}
Hence, by symmetry, $W$ tends to zero at both endpoints provided $\mu>\be$.
We shall take $\mu=(1+\e)/(p-1)$ with $\e>0$ small and choose $0<c_*\le\e/2$ in \eqref{alpha} so that $\mu-\be\ge\e/(2(p-1))$.
The gap $\mu-\be$ also enters the second variation.
In \eqref{cs-mean} a square with coefficient $-(\mu-\be)$ helps absorb the error in replacing $\mu$ by $\fr{1}{p-1}$.

The decay of $W$ keeps $t$ away from the endpoints along a maximizing sequence, but the points $x$ and $y$ may escape to infinity or approach each other.
By Lemma~\ref{lem:maximum}, after replacing $u$ by a limit of its rescalings, we may assume that $W$ attains its supremum at $(0,e_1,t_*)$.
Since $A_x,A_y>0$ there, we can vary $x,y,t$ independently.

To use the equation at $z$, we need $Du(z)\ne0$.
Observe that varying $t$ changes both differences by the same amount.
Thus, if $\Ph$ is differentiable at $t_*$, the first variation in $t$ gives
\begin{align*}
 \fr{Du(z)\cdot(y-x)}{H}=-\pa_t\log\Ph(t) \qu \text{at }t=t_*.
\end{align*}
If $\Ph$ were differentiable at $t_*=1/2$, we would only obtain $Du(z)\cdot(y-x)=0$ by the symmetry of $\Ph$.
To rule out this case, we take $\Ph$ with a corner at $1/2$.
Indeed, when both differences are positive at $t=1/2$, our choice of $\Ph$ makes $\log W-\fr{(1+\be)\e}{p-1}|1-2t|$ differentiable there.
If $t_*=1/2$, we would have at $t=t_*$
\begin{align*}
 0\ge\pa_t^+\log W-\pa_t^-\log W=\fr{4(1+\be)\e}{p-1}>0.
\end{align*}
Hence $t_*\ne1/2$, and so $\pa_t\Ph(t_*)\ne0$. It follows from the above computation that $Du(z)\cdot(y-x)\ne0$.
Moreover, varying $x$ and $y$, we see that $Du(x)\cdot(y-x)$ and $Du(y)\cdot(y-x)$ have opposite signs by \eqref{directions}.

Our purpose is now to find a variation for which the second derivative of $-\log W$ is negative on average.
At each of the three points, a displacement with mean zero and covariance proportional to $I+(p-2)\theta\otimes\theta$ makes the corresponding Hessian term vanish on average by the equation.
However, the three gradient directions may differ, and the displacements must satisfy
\begin{align*}
 \dot z=(1-t)\dot x+t\dot y+\dot t(y-x).
\end{align*}
Observe that we may prescribe $\dot z\cdot(y-x)$ even after choosing $\dot x$ and $\dot y$.
In fact, taking the inner product with $y-x$, we have
\begin{align*}
 |y-x|^2\dot t=\{\dot z-(1-t)\dot x-t\dot y\}\cdot(y-x).
\end{align*}
In the components along the segment we use a common random sign $\si=\pm1$ at $x$ and $y$ and replace $\si$ by $-\si$ at $z$.
This increases $\E\dot t^2$ without changing any of the three covariances. Here we use the fact that the coefficient $-M$ of $\dot t^2$ in \eqref{2v} is negative.

The integral $\int_0^{|1-2t|}g(r)\,dr$ in the definition of $\Ph$ in Section~\ref{sec:choice} makes this coefficient more negative near $1/2$ and less so near $0$ and $1$.
Indeed, testing the desired lower bound near $1/2$ and $0$ in Section~\ref{sec:tests}, we shall see that
\begin{align*}
 g'(0)>\fr38 \qu \text{and} \qu g(1)<\fr18,
\end{align*}
respectively.

The second variation gives the upper bound \eqref{eq:upper}.
In Section~\ref{sec:tests}, by completing squares in \eqref{eq:lower}, we obtain a lower bound which contradicts \eqref{eq:upper} for small $\e$.
For $p\ge6$ the term containing $p-6$ in \eqref{eq:lower} is nonnegative, whereas for $4\le p<6$ it has the wrong sign.
The factor $k$ in this term measures the relative excess of the weighted mean of the normalized transverse variances at $x$ and $y$ over that at $z$, as in \eqref{eq:K}.
By symmetry we may assume $s=1-2t\ge0$.
Then \eqref{eq:upper} gives $(1+2s)k\le(p-2)(1-s)$.
We use this bound twice to control the negative term.
Thus the same comparison function works for all $p\ge4$.

The preceding argument uses $\fr{p-4}{p-2}\ge0$ in \eqref{eq:cv}.
For $2<p<4$ the coefficient of $B^2$ in that estimate can be positive.
The proof by Gaussian averages in~\cite[\S 3]{LO} requires numerical estimates of certain integrals.
For $2<p\le4$, we give a proof on the cylinder $\R\ti\bS^3$.
Rescaling a nonaffine counterexample at infinity and passing to a limit, we obtain a solution $v$ satisfying
\begin{align*}
 \max_{\overline B_1}|Dv|=1 \qu \text{and} \qu |Dv(x)|\le |x|^\ga
\end{align*}
for some $0<\ga\le\be$.
Thus, writing $r=|x|$, we see that $r^{-\ga}Dv$ is bounded for $r>0$ without any homogeneity assumption on $v$.
Under the change of variables $\ell=\log r$, the annuli $R<r<\ee R$ become strips of width one.
For $\om=x/r$, set $Q(\ell,\om)=r^{-a\ga}|Dv|^{a-1}Dv$, where $a>1$ is chosen in Section~\ref{low}.

Denote by $E$ the energy density of $Q$ on $\R\ti\bS^3$ and let $d\mu=d\ell\,d\om$.
Estimating the energy on the annulus $R\le r\le\ee R$ for each $R>0$, we obtain
\begin{align*}
 \sup_{\ell_0\in\R}\int_{\ell_0\le\ell\le\ell_0+1} E\,d\mu<\infty.
\end{align*}
Summing over these strips gives at most a bound of order $R$ on $|\ell|\le R$.
We shall estimate the energy on $|\ell|\le R$ by that on just two strips.

Indeed, using the first two positive eigenvalues $3$ and $8$ of $-\De_{\bS^3}$ in Section~\ref{sph}, we obtain a quadratic form whose integral over almost every sphere is nonnegative.
Adding a divergence to this form and then interpolating twice in Section~\ref{interp}, we obtain
\begin{align*}
 \int_{|\ell|\le R} E\,d\mu\le C\int_{R<|\ell|<R+1} E\,d\mu
\end{align*}
provided $\ga\le\be\le\al$ with $c_*$ sufficiently small in \eqref{alpha}.
The integral on the right hand side comes from differentiating the cutoff in the integration by parts.

The cylinder estimate and the uniform bound on unit strips give finite total energy.
The energy on the two end strips therefore tends to zero as $R\ra\infty$.
Applying the cylinder estimate once more gives zero total energy, so $Dv=0$, contrary to $\max_{\overline B_1}|Dv|=1$.

\subsection*{Related work}

In the plane, Lindgren and Lindqvist~\cite{LiLi} proved that $Du\in C^{0,\be}_{\loc}$ for bounded $f$ and every $0<\be<1/(p-1)$.
To obtain the exponent $1/(p-1)$, Ara\'ujo, Teixeira, and Urbano~\cite{ATU} used an estimate of Baernstein and Kovalev~\cite{BK} for quasiregular gradient mappings.
For a proof based on a priori estimates, see da~Silva~\cite{dS}.

In higher dimensions, Pimentel, Rampasso, and Santos~\cite{PRS} proved $C^{1,\be}$ regularity for bounded $f$ and any prescribed $0<\be<1$, provided $p$ is sufficiently close to two.
More quantitatively, Guarnotta and Mosconi \mbox{\cite[Corollary~4.5]{GM}} obtained a gradient exponent of the form $1-C(n)(p-2)$ for $p$ near two.
Lee and Lee~\cite{LL} proved the estimate with the sharp exponent $1/(p-1)$ for $p$ sufficiently close to two.
To the best of our knowledge, this was the first proof of the conjecture for general weak solutions in higher dimensions.
Ma, Wang, and Zhu~\cite{MWZ} obtained the same estimate for sufficiently large $p$.
Under axial symmetry, Oh~\cite{Oh} proved the conjecture for all $p>2$.
For the general case, see~\cite{Hex,LO}.

Using a weighted div--curl argument, Behn, Diening, and Nowak~\cite{BDN} gave a different proof for $2<p\le23/4$ in dimension three and $2<p\le12/5$ in dimension four.
For $2<p\le7$ their method yields the corresponding estimate for planar systems of arbitrary target dimension.
We obtained both the spherical estimate \eqref{posP} and the flux $\J_0$ in Section~\ref{sph} independently.
Lemma~\ref{lem:spherical} is a special case of their spectral criterion. As we later observed, one can also use their canonical comparison and Hodge flux to obtain the right hand side of \eqref{basic} more directly.

For $f\in L^q$, $n<q<\infty$, Lee and Oh~\cite{LO} also obtained the optimal gradient exponent
\begin{align*}
 \fr{1}{p-1}\left(1-\fr nq\right).
\end{align*}
By~\cite{AZ,KM}, this estimate follows from the corresponding gradient decay estimate for $p$-harmonic functions with a larger exponent.
On the other hand, De Filippis, Kuusi, and Mingione~\cite{DKM} showed that
\begin{align*}
 |Du|^{p-2}Du\in W^{1,q}_{\loc} \qu \text{if} \qu f\in L^q_{\loc},\quad 2<q<\infty,
\end{align*}
by using the $C^{1,1/(p-1)}$ estimate for $p$-harmonic functions.

For $p$-harmonic functions themselves, the optimal gradient exponent was determined by Iwaniec and Manfredi~\cite{IM} in the plane.
Oh~\cite{OhSharp} obtained the same exponent in each fixed dimension $n\ge3$ for $p$ close to two.
For bounded $p$-harmonic functions, Nystr\"om~\cite{Nys} obtained a gradient estimate with both the H\"older exponent and the constant independent of $p\ge2$.

Interior gradient estimates also lead to Liouville theorems by scaling.
Kilpel\"ainen, Shahgholian, and Zhong~\cite{KSZ} found $\be=\be(n,p)>0$ such that every entire $p$-harmonic function with $u(x)=o(|x|^{1+\be})$ is affine.

The paper is organized as follows.
In Section~\ref{reduction} we reduce Theorems~\ref{thm} and~\ref{growth} to Proposition~\ref{liou}.
The proof of the proposition for $p\ge4$ is given in Section~\ref{high} and Appendices~\ref{couple} and~\ref{sub:square}.
Finally, we treat the case $2<p\le4$ in Sections~\ref{low}--\ref{interp} and Appendix~\ref{cylinder-app}.

\section{Reduction to a Liouville theorem}\label{reduction}

We first prove Theorem~\ref{thm} and the improved gradient estimate for $p$-harmonic functions assuming Proposition~\ref{liou}. As in~\cite[Proposition~2.4]{LO}, if either estimate fails, we can rescale a sequence of solutions and subtract their linear parts to obtain a nonaffine limit satisfying \eqref{rig}.
Here $\be$ is determined by the decay of the oscillation of the gradient and may be smaller than the exponent in the desired estimate.

Note that subtracting a linear function need not preserve $p$-harmonicity. If the gradients of the rescaled functions at the origin converge along a subsequence, adding the limiting linear function back gives an entire $p$-harmonic function, contrary to Proposition~\ref{liou}.
Otherwise the limit solves a linear elliptic equation with constant coefficients. In this case \eqref{rig} and $\be<1$ imply that the limit is affine.
Lastly, we deduce Theorem~\ref{growth} from the improved estimate and Proposition~\ref{liou}.

We recall the interior estimates used below.
For $n=4$, there exists $0<\eta=\eta(p)<1/(p-1)$ such that every solution in Theorem~\ref{thm} satisfies
\begin{align}\label{class}
\norm{Du}_{L^\infty(B_{3/4})}+[Du]_{C^{0,\eta}(B_{3/4})}
 \le C_p\bigl(\norm{Du}_{L^p(B_1)}+\norm{f}_{L^\infty(B_1)}^{1/(p-1)}\bigr).
\end{align}
Indeed, let $L=\norm{Du}_{L^p(B_1)}+\norm{f}_{L^\infty(B_1)}^{1/(p-1)}$. If $L=0$, then $u$ is constant.
Otherwise, setting $w=(u-\fint_{B_1}u)/L$, we have by homogeneity and Poincar\'e's inequality
\begin{align*}
 \norm{\De_p w}_{L^\infty(B_1)}
 =\fr{\norm{f}_{L^\infty(B_1)}}{L^{p-1}}\le1
 \qu \text{and} \qu \norm{w}_{W^{1,p}(B_1)}\le C_p.
\end{align*}
For convenience we denote $w$ again by $u$.
For $p\le4$, Serrin's local boundedness and H\"older estimates~\cite[Theorems~1, 2 and~8]{Serrin} give a uniform H\"older bound for $u$ on $B_{7/8}$.
For $p>4$ the same bound follows from Morrey's inequality.
Applying Tolksdorf's interior gradient estimate~\cite{Tol} and decreasing $\eta$ if necessary, we obtain \eqref{class}.
See also~\cite[\S 2, (C1)--(C2)]{MWZ} and~\cite[Lemma~2.1]{LO}.

In Section~\ref{high} we also need an estimate of $D^2u$ near a noncritical point of a $p$-harmonic function $u$.
Let $A_p(\xi)=|\xi|^{p-2}\xi$. By the continuity of $Du$, we can choose a neighborhood of the point in which $Du$ takes values in a closed ball not containing the origin.
For each sufficiently small $h\ne0$, set $w_h(x)=(u(x+he_i)-u(x))/h$ on a smaller ball. By \eqref{class}, $w_h$ is of class $C^{1,\eta}$ for each $h$.
In order to obtain an estimate independent of $h$, observe that
\begin{align*}
 0&=\fr{\De_p u(x+he_i)-\De_p u(x)}{h}
   =\dv\left(B_h Dw_h\right),\\
 B_h(x)&=\int_0^1 DA_p\big((1-s)Du(x)+sDu(x+he_i)\big)\,ds,
\end{align*}
where the first equation is understood in the weak sense.
Since the line segment joining the two gradients is contained in the same closed ball, $B_h$ is uniformly elliptic and $\norm{B_h}_{C^{0,\eta}}$ is bounded independently of $h$ by \eqref{class}.
Moreover, $|w_h|\le\sup|Du|$. By the interior Schauder estimate~\cite[Theorem~8.32]{GT}, we have a uniform $C^{1,\eta}$ bound for $w_h$ on smaller balls. Letting $h\ra0$, we obtain the same bound for $\pa_i u$.
Now $\tr(DA_p(Du)D^2u)=0$. Since $DA_p$ is smooth away from the origin, it follows by induction from~\cite[Theorem~6.17]{GT} that $u$ is smooth near the point.

We now choose the scales so that the right hand side of the rescaled equation tends to zero. To obtain \eqref{rig} we also need to compare the oscillations of the gradient at the two scales $r$ and $rR$.
Since $-\log(rR)=-\log r-\log R$, it is convenient to consider translates of a function on a half-line.
The following variant of~\cite[Lemma~2.3]{LO} will also be used in Section~\ref{low}.

\begin{lemma}\label{scalem}
Let $\Psi$ be continuous on a closed right half-line with $\limsup_{x\ra\infty} \Psi(x)/x=0$.
If $0\le\de_j\le1/j$ and $\Psi(x)+\de_j x$ is unbounded above for each $j$, then there exists a sequence $x_j\ra\infty$ such that
\begin{align*}
\Psi(x_j)+\de_j x_j\ge j \qu \text{and} \qu \Psi(x_j+z)-\Psi(x_j)\le |z|/j
\end{align*}
whenever $x_j+z$ belongs to the half-line.
\end{lemma}

\begin{proof}
Choose $s_j$ such that $\Psi(s_j)+\de_j s_j\ge j$ and let $x_j$ be a maximum point of $\Psi(x)-|x-s_j|/j$.
Such a point exists since the latter function tends to $-\infty$ as $x\ra\infty$.
Comparison with $s_j$ gives
\begin{align*}
 \Psi(x_j)-\Psi(s_j)\ge\fr{|x_j-s_j|}{j}\ge\de_j(s_j-x_j).
\end{align*}
Thus $\Psi(x_j)+\de_j x_j\ge j$, which forces $x_j\ra\infty$ since $\Psi$ is bounded on compact intervals.
Comparing with $x_j+z$, we obtain
\begin{equation*}
 \Psi(x_j+z)-\Psi(x_j)\le\fr{|x_j+z-s_j|-|x_j-s_j|}{j}\le\fr{|z|}{j}. \qedhere
\end{equation*}
\end{proof}

\begin{proof}[Proof of Theorem~\ref{thm} assuming Proposition~\ref{liou}]
We prove the two estimates simultaneously. For this purpose let
\begin{align*}
 (i,\si)=
 \begin{cases}
 (1,1/(p-1)) &\text{for \eqref{est}},\\
 (0,\al) &\text{for the improved estimate when }f=0.
 \end{cases}
\end{align*}
For $0<r\le1/2$, let
\begin{align*}
 \om(r)=\sup_{h,\,|y|\le r}|Dh(y)-Dh(0)|,
\end{align*}
where $h$ ranges over weak solutions in $W^{1,p}(B_1)$ with $\norm{Dh}_{L^\infty(B_1)}\le1$ and $\norm{\De_p h}_{L^\infty(B_1)}\le i$.
It suffices to show that $\om(r)\le C_pr^\si$.
Indeed, for nonconstant $u$, take $C_p\ge1$ and scale $u$ so that the right hand side of \eqref{class} equals one.
For $x\in B_{1/2}$, let $h(z)=4u(x+z/4)$.
Since $B_{1/4}(x)\subset B_{3/4}$, we have
\begin{align*}
 \norm{Dh}_{L^\infty(B_1)}\le1 \qu \text{and} \qu
 \norm{\De_p h}_{L^\infty(B_1)}\le\fr14\norm{f}_\infty\le i.
\end{align*}
Thus $h$ belongs to the class of functions in the definition of $\om$, and for $0<|x-y|\le1/8$ we obtain
\begin{align*}
 |Du(y)-Du(x)|=|Dh(4(y-x))-Dh(0)|\le\om(4|x-y|).
\end{align*}
If $|x-y|>1/8$, the estimate follows directly from \eqref{class}.

Suppose to the contrary that $\om(r)/r^\si$ is unbounded.
Since $\om\le2$, this can occur only as $r\downarrow0$, so by monotonicity $\om(r)>0$ for every $0<r\le1/2$.
The function $\om$ is also continuous.
Indeed, for $0<s<r\le1/2$ and $|y|\le r$, \eqref{class} gives
\begin{align*}
 |Dh(y)-Dh(0)|\le |Dh(y)-Dh(sy/r)|+\om(s)\le C_p(r-s)^\eta+\om(s).
\end{align*}
Thus $0\le\om(r)-\om(s)\le C_p(r-s)^\eta$.

Let $\be=\liminf_{r\downarrow0}\log\om(r)/\log r$.
Since $\log r<0$ and $\om(r)\le C_pr^\eta$, we have
\begin{align*}
 \be\ge\liminf_{r\downarrow0}\left(\eta+\fr{\log C_p}{\log r}\right)=\eta.
\end{align*}
On the other hand, if $\be>\si$, then $\om(r)\le r^\si$ for all sufficiently small $r$, a contradiction. Thus $\eta\le\be\le\si$.

We wish to find a sequence $r_j\ra0$ such that $\om(r_j)/r_j^\si\ra\infty$ and at the same time to estimate $\om(r_jR)/\om(r_j)$ in terms of $R^\be$.
For $x=-\log r\ge\log 2$, set
\begin{align*}
 \Psi(x)=\log \om(\ee^{-x})+\be x=\log\fr{\om(r)}{r^\be}.
\end{align*}
Then $\Psi$ is continuous and
\begin{align*}
 \limsup_{x\ra\infty}\fr{\Psi(x)}{x}
 =\be-\liminf_{r\downarrow0}\fr{\log \om(r)}{\log r}=0.
\end{align*}
Let $\de_j=\min\{1/j,\si-\be\}$. If $\be<\si$, then
\begin{align*}
 \limsup_{x\ra\infty}\fr{\Psi(x)+\de_j x}{x}=\de_j>0.
\end{align*}
If $\be=\si$, then $\Psi(x)+\de_jx=\log(\om(r)/r^\si)$ is unbounded above by assumption.
Hence in either case we may apply Lemma~\ref{scalem}. Let $x_j$ be as in the lemma and set $r_j=\ee^{-x_j}$. Then $r_j\ra0$ and, since $\be+\de_j\le\si$, we have
\begin{align*}
 \om(r_j)\ge\ee^j r_j^{\be+\de_j}\ge\ee^j r_j^\si.
\end{align*}
Taking $z=-\log R$ in the second inequality of Lemma~\ref{scalem}, we also have, for $0<r_jR\le1/2$,
\begin{align*}
 \log\fr{\om(r_jR)}{R^\be \om(r_j)}
 &=\Psi(x_j-\log R)-\Psi(x_j)\le\fr{|\log R|}{j}.
\end{align*}
Note that $r_j^{(p-1)\si}=r_j$ if $i=1$. Combining the above two inequalities, we obtain
\begin{align}\label{rat}
\fr{\om(r_jR)}{\om(r_j)}\le R^\be\max\{R^{1/j},R^{-1/j}\}
 \qu \text{and} \qu \fr{i r_j}{\om(r_j)^{p-1}}\le \ee^{-(p-1)j}.
\end{align}
The first estimate in \eqref{rat} will give compactness, whereas the second ensures that the right hand side of the rescaled equation tends to zero.

Choose $h_j$ so that $\max_{\overline B_{r_j}}|Dh_j-Dh_j(0)|\ge \om(r_j)/2$ and let
\begin{align*}
 u_j(x)=\fr{h_j(r_j x)-h_j(0)}{r_j\om(r_j)} \qu \text{for }x\in B_{1/r_j}.
\end{align*}
It follows from the above estimates that the oscillation of $Du_j$ on each fixed ball is bounded independently of $j$. However, $Du_j(0)$ may be unbounded. Thus we set
\begin{align*}
 a_j=Du_j(0)=\fr{Dh_j(0)}{\om(r_j)} \qu \text{and} \qu v_j(x)=u_j(x)-a_j\cdot x.
\end{align*}

In order to estimate $|Dv_j(x)-Dv_j(y)|$ for distinct points $x,y$ in a fixed ball, we first translate $r_jx$ to the origin, since $\om$ is defined in terms of the gradient at the origin. Let
\begin{align*}
 \rho=1-r_j|x|, \qu R=\fr{|x-y|}{\rho}, \qu \text{and} \qu
 \widetilde h_j(z)=\fr{h_j(r_jx+\rho z)}{\rho}.
\end{align*}
For all sufficiently large $j$ we have $\rho>0$ and $r_jR\le1/2$. Since $B_\rho(r_jx)\subset B_1$, we obtain
\begin{align*}
 \norm{D\widetilde h_j}_\infty\le1 \qu \text{and} \qu
 \norm{\De_p\widetilde h_j}_\infty\le\rho i\le i.
\end{align*}
Hence, by the definition of $\om$,
\begin{align*}
 |Dv_j(x)-Dv_j(y)|
 &=\fr{|Dh_j(r_jx)-Dh_j(r_jy)|}{\om(r_j)}\\
 &=\fr{|D\widetilde h_j(0)-D\widetilde h_j(r_j(y-x)/\rho)|}{\om(r_j)}
 \le\fr{\om(r_jR)}{\om(r_j)}.
\end{align*}
Here we have taken $\rho=1-r_j|x|$ so that $\rho\ra1$ and hence $R\ra|x-y|$.
On each fixed ball, $\rho\ge1/2$ and $\be-1/j\ge\be/2$ for all large $j$.
For $R\le1$, \eqref{rat} gives
\begin{align*}
 \fr{\om(r_jR)}{\om(r_j)}\le R^{\be-1/j}\le R^{\be/2}\le (2|x-y|)^{\be/2}.
\end{align*}
If $R>1$, then $|x-y|=\rho R\ge1/2$ and the same ratio is bounded by $R^{\be+1/j}\le(2|x-y|)^{\be+1/j}$.
Thus in either case, for each fixed ball $B$ we have
\begin{align*}
 |Dv_j(x)-Dv_j(y)|\le C(B,p)|x-y|^{\be/2}\qu \text{for }x,y\in B
\end{align*}
for all sufficiently large $j$. Since $v_j(0)=0$ and $Dv_j(0)=0$, by the Arzel\`a--Ascoli theorem and a diagonal argument we may assume that $v_j\ra v$ in $C^1_{\loc}(\R^4)$.

By our choice of $h_j$, $\max_{\overline B_1}|Dv_j|\ge1/2$. Hence the limit $v$ is nonaffine.
To recover the exponent $\be$, we return to \eqref{rat}. Indeed, fixing any two distinct points $x,y\in\R^4$ and recalling that $R\ra|x-y|>0$, we obtain
\begin{align*}
 |Dv(x)-Dv(y)|&=\lim_{j\ra\infty}|Dv_j(x)-Dv_j(y)|\\
 &\le\lim_{j\ra\infty}R^\be\max\{R^{1/j},R^{-1/j}\}=|x-y|^\be.
\end{align*}
Therefore,
\begin{align}\label{wlim}
Dv(0)=0, \qu \max_{\overline B_1}|Dv|\ge1/2, \qu \text{and} \qu [Dv]_{C^{0,\be}(\R^4)}\le1.
\end{align}

It remains to determine the equation satisfied by the limit.
For this purpose we return to $u_j=v_j+a_j\cdot x$.
Since $Du_j(x)=Dh_j(r_jx)/\om(r_j)$ and $A_p$ is homogeneous of degree $p-1$, we have
\begin{align*}
 -\dv A_p(a_j+Dv_j)=-\fr{r_j}{\om(r_j)^{p-1}}(\De_p h_j)(r_j\,\cdot).
\end{align*}
It follows from $\norm{\De_p h_j}_\infty\le i$ and \eqref{rat} that
\begin{align*}
 \norm{\dv A_p(a_j+Dv_j)}_{L^\infty(B_{1/r_j})}
 =\norm{\De_p u_j}_{L^\infty(B_{1/r_j})}
 \le\fr{i r_j}{\om(r_j)^{p-1}}\ra0.
\end{align*}
Suppose first that $a_j\ra a$ along a subsequence.
Then $A_p(a_j+Dv_j)$ converges locally uniformly to $A_p(a+Dv)$.
Passing to the limit in the weak formulation, we see that $v+a\cdot x$ is $p$-harmonic.
By \eqref{wlim} the $C^{0,\be}$ seminorm of $a+Dv$ is at most one.
Since $0<\eta\le\be\le\si\le\al$, Proposition~\ref{liou} applied to $v+a\cdot x$ implies that $v$ is affine, contrary to \eqref{wlim}.

Suppose now that $|a_j|\ra\infty$.
Passing to a subsequence, we may assume that $a_j/|a_j|\ra g\in\bS^3$.
Observe that $\dv A_p(a_j)=0$. Since $DA_p$ is homogeneous of degree $p-2$, subtracting $A_p(a_j)$ from the flux and dividing by $|a_j|^{p-2}$, we obtain
\begin{align*}
 -\dv\left(\fr{A_p(a_j+Dv_j)-A_p(a_j)}{|a_j|^{p-2}}\right)
 &=-\fr{r_j(\De_p h_j)(r_j\,\cdot)}{|a_j|^{p-2}\om(r_j)^{p-1}}\\
 &\longrightarrow0\qu \text{in }L^\infty_{\loc}.
\end{align*}
By the $C^1_{\loc}$ convergence of $v_j$, $(a_j+sDv_j)/|a_j|\ra g$ uniformly on $K\ti[0,1]$ for every compact $K\subset\R^4$.
Hence, by the homogeneity of $DA_p$ and its continuity at $g$, we obtain
\begin{align*}
 \fr{A_p(a_j+Dv_j)-A_p(a_j)}{|a_j|^{p-2}}
 &=\int_0^1 DA_p\left(\fr{a_j+sDv_j}{|a_j|}\right)Dv_j\,ds\\
 &\longrightarrow DA_p(g)Dv
\end{align*}
locally uniformly.
Passing to the limit in the weak formulation, we see that
\begin{align*}
 \dv(DA_p(g)Dv)=0 \qu \text{in }\R^4, \qu \text{where } DA_p(g)=I+(p-2)g\otimes g.
\end{align*}
Note that $DA_p(g)$ has eigenvalues $1$ and $p-1$. Hence, after a linear change of variables, $v$ is harmonic.
Fix $x\in\R^4$ and $k\in\{1,\ldots,4\}$. Since $\pa_k v-\pa_k v(x)$ satisfies the same equation, we obtain by the interior gradient estimate and \eqref{wlim}
\begin{align*}
 |D\pa_k v(x)|&\le\fr{C_p}R\sup_{y\in B_R(x)}|\pa_k v(y)-\pa_k v(x)|\\
 &\le C_p R^{\be-1}[Dv]_{C^{0,\be}(\R^4)}\le C_pR^{\be-1}.
\end{align*}
Letting $R\ra\infty$, we have $D^2v\equiv0$ since $\be\le\al<1$.
Thus $Dv\equiv Dv(0)=0$, contrary to $\max_{\overline B_1}|Dv|\ge1/2$ in \eqref{wlim}.
\end{proof}

\begin{proof}[Proof of Theorem~\ref{growth}]
By the extension in Section~\ref{intro}, we may assume that $n=4$.
Applying the $C^{1,\al}$ estimate proved above to $u(R\,\cdot)/R$ and using Caccioppoli's inequality, we obtain
\begin{align*}
 [Du]_{C^{0,\al}(B_{R/2})}
 &\le C R^{-\al-n/p}\norm{Du}_{L^p(B_R)}\\
 &\le C R^{-1-\al-n/p}\norm{u}_{L^p(B_{2R})}
 \le \fr{C}{R^{1+\al}}\sup_{B_{2R}}|u|.
\end{align*}
Since $\sup_{B_{2R}}|u|=O(R^{1+\al})$, the last expression is bounded independently of $R$ for all sufficiently large $R$.
Letting $R\ra\infty$, we have $[Du]_{C^{0,\al}(\R^n)}<\infty$. Thus \eqref{rig} holds with $\be=\al$, and the conclusion follows from Proposition~\ref{liou}.\qedhere
\end{proof}

\section{The three-point argument for \texorpdfstring{$p\ge4$}{p at least four}}\label{high}

Throughout this section we assume that $p\ge4$.
We prove Proposition~\ref{liou} using the same comparison function for all $p$ in this range.

\subsection{The comparison function and its maximum}\label{sec:maximum}

For $x\ne y$ and $0<t<1$, set \mbox{$z=(1-t)x+ty$} and define
\begin{align*}
 A_x=u(x)-u(z) \qu \text{and} \qu A_y=u(y)-u(z).
\end{align*}
We say that $(x,y,t)$ is admissible for $u$ if $A_x,A_y>0$.

\begin{lemma}\label{lem:positive-triple}
Let $u$ be a nonaffine entire $p$-harmonic function in $\R^4$.
After changing the sign of $u$ if necessary, there exist distinct points $x,y$ and $t\in(0,1)$ such that $A_x,A_y>0$.
\end{lemma}

\begin{proof}
Suppose that neither $u$ nor $-u$ admits such a triple.
Then $u(z)$ lies between $u(x)$ and $u(y)$ for any $z$ on the line segment joining $x$ and $y$.
Fix a point $x$ with $Du(x)\ne0$.
If $Du(x)\cdot(y-x)<0$, then $u((1-t)x+ty)<u(x)$ for all sufficiently small $t>0$.
Hence $u(y)<u(x)$, and similarly $u(y)>u(x)$ if $Du(x)\cdot(y-x)>0$.

Now let $y$ be on the hyperplane tangent to the level set of $u$ at $x$.
Since $Du(x)\cdot(y-x)=0$, for any $\epsilon>0$ we have
\begin{align*}
 Du(x)\cdot(y\pm\epsilon Du(x)-x)&=\pm\epsilon|Du(x)|^2,\\
 u(y-\epsilon Du(x))&\le u(x)\le u(y+\epsilon Du(x)).
\end{align*}
Letting $\epsilon\downarrow0$, we see that $u$ is constant on this hyperplane.

We claim that all such hyperplanes are parallel.
Indeed, two hyperplanes corresponding to different levels are disjoint and hence parallel.
If they correspond to the same level, let $x$ be a point of tangency of the first hyperplane.
For $\epsilon>0$ sufficiently small, $Du(x+\epsilon Du(x))\ne0$ and $u(x+\epsilon Du(x))>u(x)$.
Thus the tangent hyperplane at $x+\epsilon Du(x)$ is parallel to both.
It follows that every nonzero gradient is parallel to a fixed unit vector $e$.
Let $u_0(s)=u(se)$. Since $Du\cdot y=0$ for any $y\perp e$, we have $u(se+y)=u_0(s)$.
Taking $\phi(s)\psi(y)$ as a test function, where $\phi\in C_c^\infty(\R)$, $\psi\in C_c^\infty(e^\perp)$ and $\int_{e^\perp}\psi=1$, we obtain
\begin{align*}
 0=\int_{\R^4}|Du|^{p-2}Du\cdot D(\phi\psi)\,dx
   =\int_\R |u_0'|^{p-2}u_0'\phi'\,ds.
\end{align*}
Thus $|u_0'|^{p-2}u_0'$ is constant and $u$ is affine, a contradiction.
\end{proof}

For a three-point comparison in which $z$ varies along the segment, see Korevaar~\cite[Remark~1.1]{Kor}.
In a related parabolic problem, Chau and Weinkove~\cite[\S 2, (2.1)--(2.2)]{CW} compare the midpoint value with a power mean of the endpoint values.
When $t=1/2$, $\min\{A_x,A_y\}$ is the negative of the usual quasiconcavity function (see Greco~\cite[p.~2]{Greco}).

Given an admissible triple $(x,y,t)$, choose $r$ so that $u(z)<u(z)+r<\min\{u(x),u(y)\}$.
For $0<\mu<1$, we take the geometric mean of $r/\mu$ and $\sqrt{(A_x-r)(A_y-r)}/(1-\mu)$ with weights $\mu$ and $1-\mu$, respectively.
The following lemma gives the mean $N$ in the introduction by maximizing this expression with respect to $r$.
The advantage of this representation is that we can vary $r$ independently of $x,y,t$ in computing the second variation.

\begin{lemma}\label{lem:mean}
For $0<\mu<1$ and any two positive numbers $A_x,A_y$, the system
\begin{align}\label{eq:mean}
 A_i=(1-\mu)a_i+\mu H\qu\text{for }i\in\{x,y\},\qquad H=\fr{2a_xa_y}{a_x+a_y},
\end{align}
has a unique positive solution $(a_x,a_y)$, which depends smoothly on $(A_x,A_y)$.
With $G=\sqrt{a_xa_y}$, the function $N(A_x,A_y)=G^{1-\mu}H^\mu$ is symmetric and homogeneous of degree one, and
\begin{equation}\label{eq:linear}
 d\log N=\fr{dA_x}{2a_x}+\fr{dA_y}{2a_y}.
\end{equation}
Moreover,
\begin{align}\label{eq:testmean}
 N\le\fr{2^\mu}{1-\mu}A_x^{(1+\mu)/2}A_y^{(1-\mu)/2},
\end{align}
and the same inequality holds with $x$ and $y$ interchanged.
For $0<r<\min\{A_x,A_y\}$, we have
\begin{align*}
 F(A_x,A_y,r)\coloneqq \left(\fr{r}{\mu}\right)^\mu
 \left(\fr{\sqrt{(A_x-r)(A_y-r)}}{1-\mu}\right)^{1-\mu}\le N
\end{align*}
with equality if and only if $r=\mu H$.
\end{lemma}

\begin{proof}
For fixed $A_x,A_y$, let $F(r)=F(A_x,A_y,r)$.
Observe that
\begin{align*}
 (\log F)'(r)=\fr{\mu}{r}-\fr{1-\mu}{2}
 \left(\fr1{A_x-r}+\fr1{A_y-r}\right)
\end{align*}
decreases from $+\infty$ to $-\infty$ as $r$ increases from $0$ to $\min\{A_x,A_y\}$.
Let $r$ be the unique zero of $(\log F)'$. Then $F$ attains its maximum at $r$, and $r$ depends smoothly on $A_x,A_y$ by the implicit function theorem since $(\log F)''(r)<0$.
Setting $a_i=(A_i-r)/(1-\mu)$ for $i=x,y$, we obtain
\begin{align*}
 \fr{\mu}{r}=\fr1{2a_x}+\fr1{2a_y}=\fr1H.
\end{align*}
Hence $r=\mu H$, which gives \eqref{eq:mean} and $F(r)=G^{1-\mu}H^\mu=N$.
Conversely, any positive solution of \eqref{eq:mean} gives $(\log F)'(\mu H)=0$ with $0<\mu H<\min\{A_x,A_y\}$.
Thus $\mu H=r$ and both $a_i$ are uniquely determined. The symmetry and homogeneity of $N$ follow from \eqref{eq:mean}.

Since the coefficient of $dr$ in $d\log F$ vanishes at the maximum, we obtain
\begin{align*}
 d\log N=\fr{1-\mu}{2}\left(\fr{dA_x}{A_x-r}+\fr{dA_y}{A_y-r}\right)
 =\fr{dA_x}{2a_x}+\fr{dA_y}{2a_y}.
\end{align*}
Finally, using $H\le 2a_x$ and $(1-\mu)a_i\le A_i$, we obtain
\begin{align*}
 N=(a_xa_y)^{(1-\mu)/2}H^\mu
 \le 2^\mu a_x^{(1+\mu)/2}a_y^{(1-\mu)/2}
 \le \fr{2^\mu}{1-\mu}A_x^{(1+\mu)/2}A_y^{(1-\mu)/2},
\end{align*}
which proves \eqref{eq:testmean}.
\end{proof}

Let $0<\be<\mu<1$.
For a positive continuous function $\Ph$ on $(0,1)$ satisfying
\begin{align*}
 \Ph(t)=\Ph(1-t)\qu \text{and} \qu \Ph(t)\asymp[t(1-t)]^{(1+\be)/2},
\end{align*}
we define $W$ for each admissible triple by
\begin{align}\label{comp}
 W(u,x,y,t)=\fr{N(A_x,A_y)}{\Ph(t)|y-x|^{1+\be}}.
\end{align}

The next lemma gives the decay of $W$ as $t$ approaches either endpoint.
To obtain a maximum, we shall also rescale $u$ along a maximizing sequence.

\begin{lemma}\label{lem:maximum}
\begin{samepage}
Assume that $[Du]_{C^{0,\be}(\R^4)}\le1$.
\begin{enumerate}[(i)]
\item For every admissible triple $(x,y,t)$, we have
\begin{align*}
 W(u,x,y,t)\le C\min\{t,1-t\}^{(\mu-\be)/2},
\end{align*}
where $C$ depends only on $\be$, $\mu$, and $\Ph$.

\item Suppose further that $u$ is $p$-harmonic in $\R^4$ and has an admissible triple.
Then
\begin{align*}
 0<W_*\coloneqq\sup\{W(u,x,y,t)\mid (x,y,t)\text{ is admissible for }u\}<\infty.
\end{align*}
Moreover, there exists an entire $p$-harmonic function $u_\infty$ in $\R^4$ satisfying
\begin{align*}
 u_\infty(0)=0\qu \text{and} \qu [Du_\infty]_{C^{0,\be}(\R^4)}\le1.
\end{align*}
For some $t_*\in(0,1/2]$, the triple $(0,e_1,t_*)$ is admissible for $u_\infty$ and
\begin{align*}
 W(u_\infty,x,y,t)\le W(u_\infty,0,e_1,t_*)=W_*
\end{align*}
for every triple $(x,y,t)$ admissible for $u_\infty$.
\end{enumerate}
\end{samepage}
\end{lemma}

\begin{proof}
(i) Let $e=(y-x)/|y-x|$ and let $x_0$ be a minimum point of $u$ on the line segment $[x,y]$.
Since $u(z)<\min\{u(x),u(y)\}$, $x_0$ is an interior point of the segment and $Du(x_0)\cdot e=0$.
Thus, for any $\xi\in[x,y]$, we have
\begin{align*}
 |Du(\xi)\cdot e|=|(Du(\xi)-Du(x_0))\cdot e|
 \le|\xi-x_0|^\be\le |y-x|^\be.
\end{align*}
Integrating from $z$ to $x$ and $y$, respectively, we obtain
\begin{align*}
 A_x\le t|y-x|^{1+\be}\qu \text{and} \qu A_y\le(1-t)|y-x|^{1+\be}.
\end{align*}
By symmetry it suffices to consider $t\le1/2$.
Then \eqref{eq:testmean} and $\Ph(t)\ge c\,t^{(1+\be)/2}$ give
\begin{align*}
 W(u,x,y,t)\le C\fr{t^{(1+\mu)/2}}{t^{(1+\be)/2}}=Ct^{(\mu-\be)/2}.
\end{align*}

(ii) Since $u$ has an admissible triple, it follows from (i) that $0<W_*<\infty$.
Let $(x_j,y_j,t_j)$ be a maximizing sequence.
By interchanging $x_j$ and $y_j$ and replacing $t_j$ by $1-t_j$ if necessary, we may assume $t_j\le1/2$.
For all sufficiently large $j$, we have by (i)
\begin{align*}
 0<\fr{W_*}{2}\le W(u,x_j,y_j,t_j)\le C t_j^{(\mu-\be)/2}.
\end{align*}
As $\mu>\be$, $t_j\ge (W_*/(2C))^{2/(\mu-\be)}$ for such $j$.
Passing to a subsequence, we may assume that $t_j\ra t_*\in(0,1/2]$.

To fix the endpoints of the segments, let $r_j=|y_j-x_j|$ and choose an orthogonal map $Q_j$ such that $r_j Q_j e_1=y_j-x_j$.
Define
\begin{align*}
 u_j(\xi)=\fr{u(x_j+r_j Q_j\xi)-u(x_j)}{r_j^{1+\be}}.
\end{align*}
Note that $u_j$ is $p$-harmonic in $\R^4$ and $u_j(0)=0$.
Since $Du_j(\xi)=r_j^{-\be}Q_j^{\mathrm T}Du(x_j+r_jQ_j\xi)$, we have $[Du_j]_{C^{0,\be}}=[Du]_{C^{0,\be}}\le1$.
Moreover, the map $\xi\mapsto x_j+r_jQ_j\xi$ gives a one-to-one correspondence between the admissible triples for $u_j$ and those for $u$.
By the homogeneity of $N$, for any triple $(x,y,t)$ admissible for $u_j$ we have
\begin{align*}
 W(u_j,x,y,t)&=W(u,x_j+r_jQ_jx,x_j+r_jQ_jy,t)\le W_*,\\
 W(u_j,0,e_1,t_j)&=W(u,x_j,y_j,t_j)\ra W_*.
\end{align*}
In particular, the supremum for each $u_j$ is $W_*$.

To obtain a convergent subsequence in $C^1_{\loc}(\R^4)$, we still need to bound $Du_j(0)$ since the H\"older seminorm controls only differences of $Du_j$.
We claim that if $v$ is $p$-harmonic in $\R^4$, $[Dv]_{C^{0,\be}}\le1$ and $(0,e_1,t)$ is admissible for $v$, then
\begin{align}\label{eq:gradient-bound}
 W(v,0,e_1,t)\ge\delta>0\qu\Longrightarrow\qu |Dv(0)|\le C(p,\be,\mu,\Ph,\delta).
\end{align}
Following the proof of~\cite[Lemma~4.1]{LO}, suppose that $m\coloneqq|Dv(0)|\ge4$ and set
\begin{align*}
 R\coloneqq(m/2)^{1/\be}>2\qu \text{and} \qu w(\xi)=\fr{v(R\xi)}{Rm}.
\end{align*}
Then $w$ is $p$-harmonic, $|Dw(0)|=1$ and $[Dw]_{C^{0,\be}}\le R^\be/m=1/2$.
In particular, $1/2\le|Dw|\le3/2$ in $B_1$.
Applying the Schauder estimate in~\cite[(2.4)]{LO} to $w$ and using $D^2w(\xi)=(R/m)D^2v(R\xi)$ in $B_1$, we obtain
\begin{align*}
 \sup_{B_{R/2}}|D^2v|=\fr{m}{R}\sup_{B_{1/2}}|D^2w|
 \le C(p,\be)\fr{m}{R}.
\end{align*}
As in (i), $\pa_1v$ vanishes at some point of $[0,e_1]\subset B_{R/2}$.
It follows that
\begin{align*}
 \sup_{[0,e_1]}|\pa_1v|\le\sup_{[0,e_1]}|\pa_{11}v|\le C(p,\be)\fr{m}{R}.
\end{align*}
Integrating along $[0,e_1]$, we have $A_x/t,A_y/(1-t)\le Cm/R$.
It follows from \eqref{eq:testmean} as in (i) that
\begin{align*}
 \delta\le W(v,0,e_1,t)
 &\le C\min\{t,1-t\}^{(\mu-\be)/2}\fr{m}{R}\\
 &\le C\fr{m}{R}=C\,2^{1/\be}m^{1-1/\be}.
\end{align*}
As $\be<1$, the last expression tends to zero as $m\ra\infty$, proving \eqref{eq:gradient-bound}.

Taking $\delta=W_*/2$ in \eqref{eq:gradient-bound}, we have $|Du_j(0)|\le C$ for all large $j$.
Since $u_j(0)=0$ and $[Du_j]_{C^{0,\be}}\le1$, it follows that $u_j$ is uniformly bounded in $C^{1,\be}$ on each fixed ball.
By the Arzel\`a--Ascoli theorem and a diagonal argument, we may assume that $u_j\ra u_\infty$ in $C^1_{\loc}(\R^4)$.
Then $u_\infty(0)=0$ and $[Du_\infty]_{C^{0,\be}}\le1$.
Passing to the limit in the weak equation by the local uniform convergence of $|Du_j|^{p-2}Du_j$, we see that $u_\infty$ is $p$-harmonic.

For $u_j$ and $(0,e_1,t_j)$, we have $A_x,A_y\le1$ by the proof of (i), while
\begin{align*}
 N(A_x,A_y)=\Ph(t_j)W(u_j,0,e_1,t_j)\ra\Ph(t_*)W_*>0.
\end{align*}
Hence by \eqref{eq:testmean} both differences are bounded away from zero for large $j$.
Since $u_j(t_je_1)\ra u_\infty(t_*e_1)$, the triple $(0,e_1,t_*)$ is admissible for $u_\infty$ and
\begin{align*}
 W(u_\infty,0,e_1,t_*)=\lim_{j\ra\infty}W(u_j,0,e_1,t_j)=W_*.
\end{align*}
Finally, any triple $(x,y,t)$ admissible for $u_\infty$ is also admissible for $u_j$ for all sufficiently large $j$.
Letting $j\ra\infty$ in $W(u_j,x,y,t)\le W_*$ completes the proof.
\end{proof}

\subsection{The first and second variations}\label{sec:choice}

Suppose that $W$ attains a maximum at an admissible triple $(x,y,t)$ and that $\Ph$ is differentiable at $t$.
Keeping $x$ and $y$ fixed, we have
\begin{align*}
 0=\pa_t\log W=-\fr{Du(z)\cdot(y-x)}{H}-\pa_t\log\Ph.
\end{align*}
If $t=1/2$, then $\pa_t\Ph=0$ by symmetry, and the above identity gives only $Du(z)\cdot(y-x)=0$.
To exclude the possibility that $Du(z)=0$, we shall choose $\Ph$ with a corner at $1/2$.

Let $s=1-2t$, so that $s=0$ at the midpoint and $|s|\ra1$ as $t$ approaches either endpoint.
In this subsection we write $T=t(1-t)$ and $\la=1+\be$.
Let $0<\e<1/10$ and let $g\ge0$ be smooth on $[0,1]$ with $g(0)=0$.
For $0\le r\le1$, set $g_\e(r)=g(r)+\fr{\e}{p-1}$ and define
\begin{align*}
 \Ph(t)^{1/\la}=\sqrt T\exp\left(-\int_0^{|s|}g_\e(r)\,dr\right).
\end{align*}
Since $4T=1-s^2$ and $g(0)=0$, we have
\begin{align*}
 \log\Ph(t)=-\la\log2-\fr{\la\e}{p-1}|s|+O(s^2)\qu\text{as }s\ra0.
\end{align*}
On the other hand,
\begin{align*}
 \lim_{t\ra0}\fr{\Ph(t)}{t^{\la/2}}
 =\lim_{t\ra1}\fr{\Ph(t)}{(1-t)^{\la/2}}
 =\exp\left(-\la\int_0^1 g_\e(r)\,dr\right)>0.
\end{align*}
Thus $\Ph$ satisfies the symmetry and growth conditions imposed above.
We shall choose $g$ in Section~\ref{sec:tests} and $\mu,\e$ in the proof of Proposition~\ref{liou}.

For $0\le s\le1$, let
\begin{align}\label{eq:weight}
 d=(1-s^2)g(s),\qu h=s+d,\qu \text{and} \qu M=1+(1-s^2)d'-d^2,
\end{align}
where the prime denotes differentiation with respect to $s$.
Let $J=1-d^2-2dh$.
We shall use the same notation with $g_\e$ in place of $g$ in \eqref{eq:weight}.
In this case, for a linear variation of $t\in(0,1/2)$ with $\dot t=c$, the contribution of $\log\Ph$ to the second variation after multiplication by $4T^2/\la$ is
\begin{align*}
 \fr{4T^2}{\la}\,c^2\pa_t^2\log\Ph=-(M+h^2)c^2.
\end{align*}
After cancellation of the term $-h^2c^2$ in the derivation of \eqref{2v}, we shall compare $M$ with $J$ arising from the transverse displacements.
For this purpose we need $M\ge J$ in \eqref{eq:cv}.

\begin{lemma}\label{lem:weight}
For $0<s<1$ we have
\begin{align}\label{eq:MJ}
M-J=(1-s^2)^2(g'+2g^2).
\end{align}
If
\begin{align}\label{eq:gconditions}
 g'(s)\ge0\qu \text{and} \qu 0\le g(s)\le\min\{s/2,1/5\}\qu \text{for }0\le s\le1,
\end{align}
then for $0<s<1$ we have
\begin{align*}
 0<h\le1-d\qu \text{and} \qu M\ge J\ge(1-d)^2>0.
\end{align*}
The same bounds on $h,M,J$ hold with $g_\e$ in place of $g$ in \eqref{eq:weight}.
In this case, for $0<t<1/2$, we have
\begin{align*}
 \fr{2T}{\la}\pa_t\log\Ph=h\qu \text{and} \qu
 -\fr{4T^2}{\la}\pa_t^2\log\Ph=M+h^2.
\end{align*}
\end{lemma}

\begin{proof}
Since $h=s+d$ and $d=(1-s^2)g$, we have
\begin{align*}
 M-J&=(1-s^2)d'+2dh\\
 &=(1-s^2)^2g'-2sd+2d(s+d)=(1-s^2)^2(g'+2g^2),
\end{align*}
which proves \eqref{eq:MJ}.
Under the assumptions on $g$ in the second part of the lemma, $M\ge J$ for both $g$ and $g_\e$ since $g_\e'=g'\ge0$.
Moreover, $0\le g\le g_\e\le1/5+1/30<1/4$ as $p\ge4$ and $\e<1/10$.
Hence $2d\le(1-s^2)/2\le1-s$ in either case, and we obtain
\begin{align*}
 0<h=s+d\le1-d\qu\text{and}\qu J\ge1-d^2-2d(1-d)=(1-d)^2>0.
\end{align*}
Finally, with $g_\e$ in \eqref{eq:weight}, we have for $0<t<1/2$
\begin{align*}
 \fr{2T}{\la}\pa_t\log\Ph=2T\left(\fr{s}{2T}+2g_\e(s)\right)=s+d=h
\end{align*}
since $\pa_t T=s$, $\pa_t s=-2$ and $4T=1-s^2$.
Differentiating once more, we obtain
\begin{equation*}
 -\fr{4T^2}{\la}\pa_t^2\log\Ph=(1-s^2)h'+2sh=M+h^2. \qedhere
\end{equation*}
\end{proof}

Assume \eqref{eq:gconditions} and consider a positive maximum as in Lemma~\ref{lem:maximum}.
For simplicity, we write $u$ and $t$ for $u_\infty$ and $t_*$, respectively, so that $x=0$, $y=e_1$, and $0<t\le1/2$.
In view of the formula for $d\log N$, let
\begin{align*}
 P_x=\fr{Du(x)}{2a_x},\qu P_y=\fr{Du(y)}{2a_y},\qu \text{and} \qu P_z=\fr{Du(z)}{H}.
\end{align*}

\begin{lemma}\label{lem:directions}
At such a maximum we have $0<t<1/2$ and $Du(x),Du(y),Du(z)\ne0$.
With $g_\e$ in \eqref{eq:weight}, after rotating the coordinates about the $e_1$-axis if necessary, we have
\begin{align}\label{directions}
\fr{2T}{\la}\left(\fr{P_x}{1-t},\fr{P_y}{t},P_z\right)
   =\big(-h_i e_1+v e_2\big)_{i=x,y,z},\qquad
 (h_x,h_y,h_z)=(1+d,d-1,h),
\end{align}
for some $v\ge0$.
Moreover, $u$ is smooth near the three points and satisfies
\begin{align}\label{eq:trace}
 \tr\big(\cA(Du)D^2u\big)=0,\qquad
 \cA(P)=I+(p-2)\fr{P\otimes P}{|P|^2}\qu \text{for }P\ne0.
\end{align}
\end{lemma}

\begin{proof}
Although we have chosen $t\le1/2$, the maximum is taken over all admissible triples.
Since admissibility is an open condition, we may vary $x,y,t$ independently and, if $t=1/2$, vary $s$ on either side of zero.
In the latter case, we would have $\pa_s^+\log W\le0\le\pa_s^-\log W$.
On the other hand, $\log W-\la\e|s|/(p-1)$ is differentiable at $s=0$ since $g(0)=0$.
Hence
\begin{align*}
 \pa_s^+\log W-\pa_s^-\log W=\fr{2\la\e}{p-1}>0,
\end{align*}
a contradiction. Thus $0<s<1$.

By \eqref{eq:linear} and Lemma~\ref{lem:weight}, we have
\begin{align*}
 0=\fr{\dot W}{W}
 &=P_x\cdot\dot x+P_y\cdot\dot y-P_z\cdot\dot z
   +\la e_1\cdot(\dot x-\dot y)-\fr{\la h}{2T}\dot t\\
 &=\big(P_x-(1-t)P_z+\la e_1\big)\cdot\dot x
   +\big(P_y-tP_z-\la e_1\big)\cdot\dot y\\
 &\qu-\left(P_z\cdot e_1+\fr{\la h}{2T}\right)\dot t,
\end{align*}
where we used $\dot z=(1-t)\dot x+t\dot y+\dot t e_1$ in the last equality.
Since $\dot x,\dot y,\dot t$ are arbitrary, it follows that
\begin{align*}
 P_x=(1-t)P_z-\la e_1,\qu P_y=tP_z+\la e_1,\qu \text{and} \qu
 P_z\cdot e_1=-\fr{\la h}{2T}.
\end{align*}
Choose a unit vector $e_2\perp e_1$ so that $(2T/\la)P_z=-he_1+ve_2$ for some $v\ge0$.
Since $h=1-2t+d$, we have
\begin{align*}
 \fr{2T}{\la}\fr{P_x}{1-t}&=-(h+2t)e_1+ve_2=-(1+d)e_1+ve_2,\\
 \fr{2T}{\la}\fr{P_y}{t}&=\{2(1-t)-h\}e_1+ve_2=(1-d)e_1+ve_2,
\end{align*}
which proves \eqref{directions}. By Lemma~\ref{lem:weight}, $0<h\le1-d$, and hence all three gradients are nonzero.
By Section~\ref{reduction}, $u$ is smooth near these points and we obtain \eqref{eq:trace} by dividing the equation by $|Du|^{p-2}$.
\end{proof}

We average the second variation as in~\cite[Lemma~4.2]{LO}.
Indeed, if $\xi$ has mean zero and covariance $q\cA(Du(x))$ for some $q>0$, then by \eqref{eq:trace},
\begin{align*}
 \E D^2u(x)[\xi,\xi]
 =\tr\bigl(D^2u(x)\,\E[\xi\otimes\xi]\bigr)
 =q\tr\bigl(\cA(Du(x))D^2u(x)\bigr)=0.
\end{align*}
We wish to eliminate the second derivatives at $y$ and $z$ in the same way.
However, once the displacements of $x$ and $y$ are given, varying $t$ changes the displacement of $z$ only in the $e_1$ direction.
For a related choice of the mixed terms in a two-point argument, see Andrews and Clutterbuck~\cite[proof of Theorem~3.1]{AC09}.

At the maximum in Lemma~\ref{lem:directions}, set $r=\mu H$.
Throughout the three-point argument we write $b=(a_y-a_x)/(a_x+a_y)$, so that $H/a_x=1+b$ and $H/a_y=1-b$.
We continue to use $g_\e$ in \eqref{eq:weight}.
Let $x,y,t,r$ vary linearly with velocities $\xi,\eta,c,\dot r$, respectively.
Set
\begin{align*}
 \ze=\dot z=(1-t)\xi+t\eta+ce_1\qu \text{and} \qu \chi=2T(\eta-\xi),
\end{align*}
and define $S,V,R$ by
\begin{align*}
 (S+V,S-V,R)=\fr{2T}{\la}\left(\fr{\dot A_x}{a_x},\fr{\dot A_y}{a_y},\fr{\dot r}{r}\right).
\end{align*}
Since $\dot W=0$, it follows from \eqref{eq:linear} and Lemma~\ref{lem:weight} that
\begin{align*}
 S&=\fr{T}{\la}\left(\fr{\dot A_x}{a_x}+\fr{\dot A_y}{a_y}\right)
   =\fr{2T}{\la}\fr{\dot N}{N}\\
  &=\fr{2T}{\la}\left(\la e_1\cdot(\eta-\xi)+c\pa_t\log\Ph\right)=\chi_1+hc.
\end{align*}

\begin{lemma}\label{lem:second-variation}
Suppose that $(\xi,\eta,c)$ has mean zero and finite support, and that the covariances of $\xi,\eta,\ze$ are positive multiples of $\cA(P_x),\cA(P_y),\cA(P_z)$, respectively.
Then for any $R$, chosen separately for each variation, we have
\begin{align}\label{2v}
 0\le\E\left[\sum_{j=2}^4 \chi_j^2+\be S^2-Mc^2+2vc\chi_2+\la\mathcal Q(S,V,R)\right],
\end{align}
where
\begin{align*}
 \mathcal Q(S,V,R)=\fr{\mu(R-S)^2+(V-\mu bR)^2}{1-\mu}.
\end{align*}
\end{lemma}

\begin{proof}
By \eqref{comp} and Lemma~\ref{lem:mean}, we have
\begin{align*}
 -\log F(A_x,A_y,r)+\la\log|y-x|+\log\Ph(t)
 \ge-\log W(u,x,y,t)\ge-\log W_*,
\end{align*}
with equality at $(0,e_1,t_*,\mu H)$.
Since $0<\mu H<\min\{A_x,A_y\}$, this is an interior minimum even when $r$ varies independently of $x,y,t$.
Thus the second derivative of the left hand side is nonnegative for each variation.

We multiply the second derivative by $4T^2/\la$.
Since $A_i-r=(1-\mu)a_i$, $r/a_x=\mu(1+b)$ and $r/a_y=\mu(1-b)$, we have
\begin{align*}
 \fr{2T}{\la}\fr{\dot A_x-\dot r}{A_x-r}&=\fr{S-\mu R+(V-\mu bR)}{1-\mu},\\
 \fr{2T}{\la}\fr{\dot A_y-\dot r}{A_y-r}&=\fr{S-\mu R-(V-\mu bR)}{1-\mu}.
\end{align*}
Adding the terms quadratic in the first derivatives arising from $-\log F$, we obtain
\begin{align*}
 \la\left\{\mu R^2+\fr{(S-\mu R)^2+(V-\mu bR)^2}{1-\mu}\right\}
 =\la\{S^2+\mathcal Q(S,V,R)\},
\end{align*}
where we used $\mu(1-\mu)R^2+(S-\mu R)^2=(1-\mu)S^2+\mu(R-S)^2$.

Since $\ddot r=0$, the remaining terms in the second derivative of $-\log F$, before multiplication by $4T^2/\la$, are
\begin{align*}
 -\fr{\ddot A_x}{2a_x}-\fr{\ddot A_y}{2a_y}
 &=-\fr{D^2u(x)[\xi,\xi]}{2a_x}-\fr{D^2u(y)[\eta,\eta]}{2a_y}\\
 &\qu+\fr{D^2u(z)[\ze,\ze]}{H}+P_z\cdot\ddot z.
\end{align*}
By \eqref{eq:trace} and the assumptions on the covariances, the three terms involving $D^2u$ have mean zero.
On the other hand, differentiating $z=x+t(y-x)$ twice, we obtain
$\ddot z=2c(\eta-\xi)=c\chi/T$.
Hence by \eqref{directions},
\begin{align*}
 \fr{4T^2}{\la}P_z\cdot\ddot z
 =\fr{4T}{\la}cP_z\cdot\chi=2c(-h\chi_1+v\chi_2).
\end{align*}
Since $y-x=e_1$ at the maximum, the contribution of $\la\log|y-x|$ is
\begin{align*}
 4T^2\big\{|\eta-\xi|^2-2(\eta_1-\xi_1)^2\big\}
 =\sum_{j=2}^4\chi_j^2-\chi_1^2.
\end{align*}
Adding $-(M+h^2)c^2$ from Lemma~\ref{lem:weight} and taking expectations, we obtain \eqref{2v} since
\begin{equation*}
 \la S^2-\chi_1^2-2hc\chi_1-h^2c^2=\la S^2-(\chi_1+hc)^2=\be S^2. \qedhere
\end{equation*}
\end{proof}

Since $M>0$, we wish to make $\E c^2$ large while satisfying the covariance conditions in Lemma~\ref{lem:second-variation}.
Once $\xi$ and $\eta$ are fixed, varying $c$ changes only the first component of $\ze$.
By \eqref{directions}, the three gradients lie in the plane spanned by $e_1$ and $e_2$, and each $\cA(P_i)$ acts as the identity on its orthogonal complement.
We therefore consider the two subspaces separately.

In Appendix~\ref{couple} we use two independent symmetric signs in the plane and correlate $\xi_j$ and $\eta_j$ for $j=3,4$ to prescribe the variance of $\ze_j$.
Let $k_z$ be the common variance of $\ze_3$ and $\ze_4$, and let $(1+k)k_z$ be the weighted average of the normalized endpoint variances in \eqref{eq:K}.
One of the signs, say $\si$, occurs only in the first components.
We may therefore reverse its sign at $z$ without changing the covariance there.
With this choice the coefficient of $\si$ in $c=\ze_1-(1-t)\xi_1-t\eta_1$ is
\begin{align*}
 -\sqrt{p-1}\,k_z-\sqrt{p-1}\,(1+k)k_z=-\sqrt{p-1}\,(k+2)k_z,
\end{align*}
as in \eqref{plane}.
Thus, after division by $(p-1)k_z^2$, this sign contributes $-M(k+2)^2$ to $-M\E c^2$, giving the first term in \eqref{eq:Tb} upon transposition.

In the following lemma and in Section~\ref{sec:tests}, we return to $g$ in \eqref{eq:weight}.
Let $\tau=1/(p-2)$ and $e=s+2d$.
Recall that $1-s=2t$.

\begin{lemma}\label{lem:disp}
There exist absolute constants $0<\e_0<1/10$ and $C>0$ with the following property.
Suppose that $g$ is smooth and satisfies \eqref{eq:gconditions}, $0<\e\le\e_0$ and
\begin{align*}
 \left|\mu-\fr{1}{p-1}\right|\le\fr{\e}{p-1}\qu \text{and} \qu
 \mu-\be\ge\fr{\e}{2(p-1)}.
\end{align*}
Then at the maximum in Lemma~\ref{lem:directions} there exists $k\ge0$ such that
\begin{align}\label{eq:upper}
 (1+2s)k\le(p-2)(1-s)\qu \text{and} \qu F_b(k)\le C\e(k^2+1-s),
\end{align}
where
\begin{equation}\label{eq:Tb}
\begin{aligned}
 F_b(k)&=M(k+2)^2-3(1+\tau)(1-s)(1+e)k\\
 &+\big[3\{h+\tau(1+e)\}^2+3\tau(1+d)^2-2\tau J\big]k^2\\
 &-\fr{3}{p-1}(s-b-dk)^2-(1+2\tau)(1-b^2)(1+k)^2\\
 &-\{b(1+k)+e\}^2-\tau(b-d)^2k^2.
\end{aligned}
\end{equation}
\end{lemma}

The proof of Lemma~\ref{lem:disp} is given in Appendix~\ref{couple}.
The last three terms in \eqref{eq:Tb} arise from differentiating the mean.
The error in \eqref{eq:upper} comes from replacing $g_\e$ by $g$ and $\mu$ by $1/(p-1)$.
Here the lower bound on $\mu-\be$ allows us to absorb part of this error by means of the square with coefficient $-(\mu-\be)$ in \eqref{cs-mean}.

\subsection{Choice of \texorpdfstring{$g$}{g} and the lower bound}\label{sec:tests}

In view of \eqref{eq:upper}, it suffices to choose $g$ so that $F_b(k)\ge c(k^2+1-s)$ for some absolute constant $c>0$ throughout the range stated below.
We include $b=\pm1$ although $|b|<1$ at a maximum.
To find necessary conditions on $g$, we take the largest allowed value of $k$ as $s\downarrow0$ and $k=0$ as $s\uparrow1$.

\begin{lemma}\label{lem:tests}
Suppose that for some $c>0$,
\begin{align*}
 F_b(k)\ge c(k^2+1-s)
\end{align*}
whenever $p\ge4$, $0<s<1$, $|b|\le1$ and $0\le k\le(p-2)(1-s)/(1+2s)$.
Then $g'(0)>3/8$ and $g(1)<1/8$.
\end{lemma}

\begin{proof}
Let $b=0$ and $k=(p-2)(1-s)/(1+2s)$.
As $s\downarrow0$, we have $k\ra p-2$, $d,h,e\ra0$, $J\ra1$ and $M\ra1+g'(0)$.
Thus, setting $s=0$ in \eqref{eq:Tb} and using $\tau(p-2)=1$, we obtain
\begin{align*}
 F_0(p-2)&=p^2(1+g'(0))-3(p-1)+3+(p-2)-(1+2\tau)(p-1)^2\\
 &=p^2g'(0)-2p+3-\fr{2}{p-2}.
\end{align*}
For $p=4$, the lower bound gives $16g'(0)-6\ge5c>0$, which implies $g'(0)>3/8$.
Observe that the condition $F_0(p-2)>0$ is most restrictive at $p=4$ since
\begin{align*}
 \fr{2p-3+2/(p-2)}{p^2}\le\fr{2(p-1)}{p^2}\le\fr38\qu \text{for }p\ge4.
\end{align*}
At $p=6$ this condition gives $g'(0)>19/72$.

Next let $b=1$ and $k=0$.
Since $d(1)=0$ and $d'(1)=-2g(1)$ by \eqref{eq:weight}, we have as $s\uparrow1$
\begin{align*}
 e&=1+\{4g(1)-1\}(1-s)+O((1-s)^2),\\
 M&=1-4g(1)(1-s)+O((1-s)^2).
\end{align*}
It follows that
\begin{align*}
 c&\le\lim_{s\uparrow1}\fr{F_1(0)}{1-s}
 =\lim_{s\uparrow1}\fr{4M-(1+e)^2-3(1-s)^2/(p-1)}{1-s}\\
 &=-16g(1)-4\{4g(1)-1\}=4(1-8g(1)).
\end{align*}
Hence $g(1)<1/8$.
\end{proof}

By Lemma~\ref{lem:tests}, we cannot take $g(s)=qs$ since $g'(0)=g(1)$.
For $g(s)=qs/(1+s)^2$, however, we have $g'(0)=q$ and $g(1)=q/4$.
Hence the two conditions are equivalent to $3/8<q<1/2$.
Taking $q=2/5$, we set
\begin{align}\label{eq:profile}
 g(s)=\fr{2s}{5(1+s)^2}\qu \text{and} \qu d=\fr{2s(1-s)}{5(1+s)}.
\end{align}
Since $g'(s)=2(1-s)/(5(1+s)^3)\ge0$, we have $0\le g(s)\le\min\{2s/5,g(1)\}$.
As $g(1)=1/10$, this proves \eqref{eq:gconditions}.

For this choice of $g$, the following lemma gives the desired lower bound.
In order to deal with the term containing $p-6$ when $4\le p<6$, we keep the terms involving $d(1-b)$ and $s(1-s)$.

\begin{lemma}\label{lem:admissible-bound}
Let $g$ be given by \eqref{eq:profile} and suppose that $p\ge4$, $0\le s<1$, $|b|\le1$, and $k\ge0$.
Then
\begin{equation}\label{eq:lower}
\begin{aligned}
 F_b(k)\ge{}& c(k^2+1-s)+4\tau k\left\{(s-b)^2+
 \left(\fr{p-6}{2}s+3d\right)(1-b)+\fr{2}{5}s(1-s)\right\}\\
 &+4d(1-b)+\fr{2}{25}s(1-s),
\end{aligned}
\end{equation}
where $c>0$ is an absolute constant.
If in addition $(1+2s)k\le(p-2)(1-s)$, then
\begin{align*}
 F_b(k)\ge c(k^2+1-s)
\end{align*}
with the same constant $c$ as in \eqref{eq:lower}.
\end{lemma}

\begin{proof}
We prove \eqref{eq:lower} in Appendix~\ref{sub:square} by comparing the constant and linear terms with their values at $b=1$ and completing a square in $k$.
If $p\ge6$, every term in braces is nonnegative, and the conclusion follows immediately.
For $4\le p<6$, however, as $s\uparrow1$ the expression in braces tends to
\begin{align*}
 (1-b)\left(1-b-\fr{6-p}{2}\right),
\end{align*}
which is negative for $0<1-b<(6-p)/2$.

For $4\le p<6$, we use the upper bound on $k$ twice.
First, since $\tau k(1+2s)\le1-s$, we have
\begin{align*}
 4d(1-b)\ge 4\tau k\fr{(1+2s)d}{1-s}(1-b).
\end{align*}
Adding this contribution to the term in $1-b$ in braces and using \eqref{eq:profile}, we obtain
\begin{align*}
 \fr{p-6}{2}s+3d+\fr{(1+2s)d}{1-s}
 &\ge -s+\fr{2s}{5}\fr{4-s}{1+s}\\
 &\ge -s+\fr{3s}{5}=-\fr{2s}{5}.
\end{align*}
Now $-\tfrac25s(1-b)+\tfrac25s(1-s)=-\tfrac25s(s-b)$.
Hence by \eqref{eq:lower}, completing the square in $s-b$, we have
\begin{align*}
 F_b(k)-c(k^2+1-s)
 &\ge4\tau k\{(s-b)^2-\tfrac{2}{5}s(s-b)\}+\tfrac{2}{25}s(1-s)\\
 &=4\tau k(\tfrac45s-b)^2+\tfrac{2}{25}s(1-s-2\tau sk)\ge0,
\end{align*}
where in the last inequality we used the upper bound on $k$ once more in the form $1-s-2\tau sk\ge\tau k$.
\end{proof}

\begin{proof}[Proof of Proposition~\ref{liou} for $p\ge4$]
Let $\e_0,C$ be as in Lemma~\ref{lem:disp} and $c$ as in Lemma~\ref{lem:admissible-bound}.
Take
\begin{align*}
 \e=\min\left\{\e_0,\fr{c}{2C}\right\}\qu \text{and} \qu
 \mu=\fr{1+\e}{p-1}
\end{align*}
and choose $0<c_*\le\e/2$ in \eqref{alpha}.
Suppose to the contrary that a nonaffine entire $p$-harmonic function $u$ in $\R^4$ satisfies \eqref{rig}.
Since $p\ge4$ and $\be\le\al=(1+c_*)/(p-1)$, we have
\begin{align*}
 \mu-\fr1{p-1}&=\fr{\e}{p-1},\\
 \mu-\be&\ge\mu-\al=\fr{\e-c_*}{p-1}\ge\fr{\e}{2(p-1)}.
\end{align*}
Thus $0<\be<\mu<1$ and the hypotheses on $\mu$ and $\be$ in Lemma~\ref{lem:disp} are satisfied.

After multiplying $u$ by a positive constant, we may assume that $[Du]_{C^{0,\be}}\le1$.
By Lemma~\ref{lem:positive-triple}, we may also assume that $u$ has an admissible triple by changing its sign if necessary.
For the weight defined by $g_\e$, Lemmas~\ref{lem:maximum} and~\ref{lem:directions} give
\begin{align*}
 W(u_\infty,0,e_1,t_*)=W_*>0\qu\text{for some }0<t_*<1/2.
\end{align*}
Let $s=1-2t_*$ and take $k$ as in \eqref{eq:upper} of Lemma~\ref{lem:disp}.
By the first inequality in \eqref{eq:upper}, we may apply Lemma~\ref{lem:admissible-bound} to this $k$.
Combining the lower bound with the second inequality and using $k^2+1-s\ge2t_*>0$, we obtain the contradiction
\begin{equation*}
 c\le\fr{F_b(k)}{k^2+1-s}\le C\e\le\fr{c}{2}. \qedhere
\end{equation*}
\end{proof}

For $2<p<4$, the difficulty already arises in the proof of Lemma~\ref{lem:disp}.
Indeed, the coefficient of $B^2$ in \eqref{eq:cv} is
\begin{align*}
 \fr{(2\tau-1)v^2+2\tau J-M}{p-1},
\end{align*}
which is positive for fixed $s$ and sufficiently large $v$ since $2\tau-1=(4-p)/(p-2)>0$.

\section{A power of the gradient for \texorpdfstring{$2<p\le4$}{p between two and four}}\label{low}

Throughout Sections~\ref{low}--\ref{interp}, we assume that $2<p\le4$.
We first recall the rescaling leading to~\cite[(3.56)]{LO}, which gives a bound for the gradient both near the origin and at infinity.

\begin{lemma}\label{lem:normalized-limit}
Suppose that $u$ is a nonaffine entire $p$-harmonic function in $\R^4$ satisfying \eqref{rig}.
Then there exist $0<\ga\le\be$ and a function $v$ such that
\begin{align}\label{normv}
 \De_p v=0\qu \text{in }\R^4,\qu
 \max_{\overline B_1}|Dv|=1,\qu \text{and} \qu |Dv(x)|\le|x|^\ga.
\end{align}
\end{lemma}

\begin{proof}
Let $m(R)=\max_{\overline B_R}|Du|$. Although $m(R)\le CR^\be$ for large $R$ by \eqref{rig}, it may happen that $R^{-\be}m(R)\ra0$.
For $m(R)>0$, consider
\begin{align*}
 w_R(x)=\fr{u(Rx)-u(0)}{Rm(R)}.
\end{align*}
Since $Dw_R(x)=Du(Rx)/m(R)$, we have
\begin{align*}
 \max_{\overline B_1}|Dw_R|=1\qu\text{and}\qu
 \max_{\overline B_r}|Dw_R|=\fr{m(rR)}{m(R)}.
\end{align*}
We apply Lemma~\ref{scalem} to estimate the last quotient along a sequence $R_j\ra\infty$.

Since $u$ is nonaffine, we may fix $x,y$ such that $Du(x)\ne Du(y)$.
Applying \eqref{class} to $u(R\,\cdot)/R$ at $x/R$ and $y/R$, we obtain for all sufficiently large $R$
\begin{align*}
 0<|Du(x)-Du(y)|\le C_p m(R)\left(\fr{|x-y|}{R}\right)^\eta.
\end{align*}
Combining this with \eqref{rig}, we have
\begin{align*}
 cR^\eta\le m(R)\le |Du(0)|+[Du]_{C^{0,\be}(\R^4)}R^\be\le CR^\be.
\end{align*}
Hence $\eta\le\ga\le\be$, where
\begin{align*}
 \ga\coloneqq\limsup_{R\ra\infty}\fr{\log m(R)}{\log R}.
\end{align*}

To verify the hypotheses of Lemma~\ref{scalem}, let $\Psi(z)=\log m(\ee^z)-\ga z$ for large $z$.
Then $\Psi$ is continuous on a closed right half-line and
\begin{align*}
 \limsup_{z\ra\infty}\fr{\Psi(z)}z
 =\limsup_{R\ra\infty}\fr{\log m(R)}{\log R}-\ga=0.
\end{align*}
Hence $\Psi(z)+z/j$ is unbounded above for every $j$.
By Lemma~\ref{scalem} with $\de_j=1/j$, there exists a sequence $z_j\ra\infty$ such that
\begin{align*}
 \Psi(z_j+\log r)-\Psi(z_j)\le\fr{|\log r|}{j}
\end{align*}
whenever $z_j+\log r$ belongs to the half-line.
Set $R_j=\ee^{z_j}$ and $v_j=w_{R_j}$. Thus, for each $r>0$ and all sufficiently large $j$, Lemma~\ref{scalem} gives
\begin{align*}
 \max_{\overline B_r}|Dv_j|=\fr{m(rR_j)}{m(R_j)}
 &=r^\ga\exp\{\Psi(z_j+\log r)-\Psi(z_j)\}\\
 &\le r^\ga\max\{r^{1/j},r^{-1/j}\}.
\end{align*}
Applying \eqref{class} to $v_j(2r\,\cdot)/(2r)$ and using the preceding bound with $2r$ in place of $r$, we have
\begin{align*}
 r^\eta[Dv_j]_{C^{0,\eta}(B_r)}
 \le C_p\max_{\overline B_{2r}}|Dv_j|\le C(p,r)
\end{align*}
for all large $j$.
Since $v_j(0)=0$, the Arzel\`a--Ascoli theorem and a diagonal argument give, up to a subsequence, $v_j\ra v$ in $C^1_{\loc}(\R^4)$.
Passing to the limit in the weak equation, we see that $v$ is $p$-harmonic. Moreover, since $\max\{r^{1/j},r^{-1/j}\}\ra1$ for each fixed $r>0$,
\begin{align*}
 \max_{\overline B_1}|Dv|=1\qu\text{and}\qu
 \max_{\overline B_r}|Dv|\le r^\ga
\end{align*}
for every $r>0$. Taking $r=|x|$ gives the desired bound for $x\ne0$, and $Dv(0)=0$ by continuity.
\end{proof}

Fix $v$ satisfying \eqref{normv} and let $X=|Dv|^{a-1}Dv$ for some $a>1$ to be chosen.
At a point where $Dv\ne0$, take $e=Dv/|Dv|$ as the first coordinate vector. Then
\begin{align*}
 DX=(\pa_k X_i)_{i,k=1}^4
 &=|Dv|^{a-1}\{I+(a-1)e\otimes e\}D^2v\\
 &=|Dv|^{a-1}\operatorname{diag}(a,1,1,1)D^2v.
\end{align*}
Denote by $Y$ and $S$ the lower left and lower right blocks of $DX$, respectively.
By the symmetry of $D^2v$ and the equation $(p-1)v_{11}+\sum_{i=2}^4v_{ii}=0$, we have
\begin{align*}
 (DX)_{1k}&=a|Dv|^{a-1}v_{1k}=a(DX)_{k1},\qu k=2,3,4,\\
 (DX)_{11}&=a|Dv|^{a-1}v_{11}=-\fr{a}{p-1}\tr S.
\end{align*}
Thus, setting $b=a/(p-1)$, we obtain
\begin{align*}
 DX=\begin{pmatrix}-b\tr S& aY^{\mathrm{T}}\\ Y&S\end{pmatrix},
 \qu Y\in\R^3,\qu \text{and} \qu S=S^{\mathrm{T}}.
\end{align*}

For fixed $Y$ and $S$, only the first row of $DX$ depends on $p$ and $a$.
For the interpolation in Section~\ref{interp}, we choose $a$ so that both $a$ and $b$ are affine in $\theta\coloneqq 4(p-2)/(p+4)\in(0,1]$.
Indeed, we have
\begin{align*}
 \fr ab=p-1=\fr{4+5\theta}{4-\theta}.
\end{align*}
Hence we may take
\begin{align}\label{eq:power-coeff}
 a=1+\fr{5\theta}{4},\qu \text{so that} \qu b=1-\fr{\theta}{4}\ge\fr34.
\end{align}

To estimate $DX$ across $\{Dv=0\}$, we apply the result of Dong, Peng, Zhang, and Zhou~\cite{DPZZ} with $p+2-2a$ in place of their $\ga$.
In dimension four the required condition is
\begin{align*}
 a>\max\left\{\fr13,\fr{p-1}{3}\right\}=\fr{p-1}{3},
\end{align*}
which follows from $b\ge3/4$ in \eqref{eq:power-coeff}.
Hence $X\in W^{1,2}_{\loc}(\R^4)$ and for any two concentric balls $B_R$ and $B_{2R}$, we have
\begin{align}\label{eq:DX-ball}
 \int_{B_R}|DX|^2\,dx\le\fr{C_p}{R^2}\int_{B_{2R}}|X|^2\,dx.
\end{align}
On $\{Dv\ne0\}$ the weak derivative agrees with the matrix computed above.
On $\{Dv=0\}=\{X=0\}$ we have $DX=0$ almost everywhere since the weak gradient of each component of $X$ vanishes almost everywhere on its zero set.

We now write
\begin{align*}
 \nu=(p-1)\ga\qu \text{and} \qu s=a\ga=b\nu.
\end{align*}
Note that $\ga=1/(p-1)$ corresponds to $\nu=1$.
To prove Proposition~\ref{liou} for $2<p\le4$, it suffices to rule out \eqref{normv} for $0<\nu\le1+\delta\theta$ with some absolute constant $0<\delta\le1$.
Indeed, taking $c_*\le\delta/2$ in \eqref{alpha} and using $\theta=4(p-2)/(p+4)\ge(p-2)/2$, we have
\begin{align*}
 0<\nu\le(p-1)\be\le1+c_*\min\{p-2,1\}
 \le1+\fr{\delta}{2}(p-2)\le1+\delta\theta.
\end{align*}

In what follows we assume this bound on $\nu$, with $\delta$ to be chosen.
For $x=r\om\ne0$, where $r=|x|$, let
\begin{align*}
 \ell=\log r,\qu Q(\ell,\om)=r^{-s}X(r\om),\qu d\mu=d\ell\,d\om=r^{-4}\,dx.
\end{align*}
In these coordinates dilations correspond to translations in $\ell$.
It follows from $X\in W^{1,2}_{\loc}(\R^4)$ that $Q\in W^{1,2}_{\loc}(\R\ti\bS^3)$.
Moreover, $|Q|=r^{-s}|Dv|^a\le r^{-s+a\ga}=1$ by \eqref{normv}.
Recalling that $\pa_\ell=r\pa_r$ and $X=r^sQ$, we have
\begin{align*}
 M\coloneqq r^{1-s}DX
 &=r^{-s}\{(\pa_\ell X)\otimes\om+\ang X\}\\
 &=(\pa_\ell Q+sQ)\otimes\om+\ang Q.
\end{align*}
Here the $i$th row of $\ang Q$ is the spherical gradient of $Q_i$. In particular, $(\ang Q)\om=0$.

We define the energy density by
\begin{align*}
 E\coloneqq |Q|^2+|M|^2=r^{-2s}\bigl(|X|^2+r^2|DX|^2\bigr).
\end{align*}
Note that $e=Q/|Q|$ on $\{Q\ne0\}$.
Since $M=0$ almost everywhere on $\{Q=0\}$, we may take any unit vector for $e$ on this set.
Thus, in an orthonormal basis with first vector $e$, the matrix $M$ has the same block form as $DX$ almost everywhere.
From now on, $Y$ and $S$ denote the lower left and lower right blocks of $M$, respectively.

We conclude this section by deriving a uniform bound for the energy on strips of width one.

\begin{lemma}\label{lem:gradient-power}
For $v$ satisfying \eqref{normv}, we have
\begin{align}\label{eng}
 \sup_{\ell_0\in\R}\int_{\ell_0\le\ell\le\ell_0+1} E\,d\mu<\infty.
\end{align}
\end{lemma}

\begin{proof}
Set $R=\ee^{\ell_0}$. Then the strip $\ell_0\le\ell\le\ell_0+1$ corresponds to the annulus $R\le r\le\ee R$.
Applying \eqref{eq:DX-ball} on $B_{\ee R}$ and using $s>0$ and $|X(x)|\le |x|^s$, we obtain
\begin{align*}
 \int_{R\le r\le\ee R}|M|^2\,d\mu
 &=\int_{R\le r\le\ee R}r^{-2-2s}|DX|^2\,dx\\
 &\le R^{-2-2s}\int_{B_{\ee R}}|DX|^2\,dx\\
 &\le C_p R^{-4-2s}\int_{B_{2\ee R}}|x|^{2s}\,dx
 =C_p\int_{B_{2\ee}}|y|^{2s}\,dy.
\end{align*}
Here we used the change of variables $x=Ry$ in the last equality.
Thus the integral of $|M|^2$ is bounded independently of $R$.
Since $|Q|\le1$, the integral of $|Q|^2$ over the strip is at most $|\bS^3|$, which proves \eqref{eng}.
\end{proof}

\section{An energy estimate on finite cylinders}\label{sph}

Summing \eqref{eng} over unit strips gives a bound of order $R$ for the energy on $|\ell|\le R$ as $R\ra\infty$.
In this section and the next we shall prove that for any $R>0$,
\begin{align*}
 \int_{|\ell|\le R}E\,d\mu\le C_{p,\nu}\int_{R<|\ell|<R+1}E\,d\mu.
\end{align*}
By \eqref{eng}, the right hand side is bounded independently of $R$. Hence $\int E\,d\mu<\infty$.
Now the right hand side tends to zero as $R\ra\infty$, which implies that $E=0$ almost everywhere.

Let $\phi\in C_c^\infty(\R\ti\bS^3)$ and let $F$ be a smooth vector field with values in $\R^4$.
Since $rD_x\phi=(\pa_\ell\phi)\om+\ang\phi$ and $d\mu=r^{-4}\,dx$, integration by parts gives
\begin{align*}
 \int rD_x\phi\cdot F\,d\mu
 &=\int D_x\phi\cdot r^{-3}F\,dx\\
 &=-\int\phi\,\dv_x(r^{-3}F)\,dx
 =-\int\phi\,\N F\,d\mu,
\end{align*}
where
\begin{align*}
 \N F\coloneqq r^4\dv_x(r^{-3}F)=r\dv_x F-3\om\cdot F.
\end{align*}

We wish to find a quadratic form $P$ and a vector field $\J$ such that
\begin{gather*}
 \int_{\bS^3}P\,d\om\ge0\qu \text{for almost every }\ell,\\
 P+\N\J\le -c_{p,\nu}E\qu \text{and} \qu |\J|\le CE\qu \text{almost everywhere}.
\end{gather*}
Observe that for any nonnegative $\ze\in C_c^\infty(\R)$,
\begin{align*}
 \int\ze(\ell)P\,d\mu
 =\int_{\R}\ze(\ell)\left(\int_{\bS^3}P\,d\om\right)d\ell\ge0.
\end{align*}
Take $\ze=1$ on $|\ell|\le R$ with $|\ze'|\le2$ and $\ze'$ supported on $R<|\ell|<R+1$.
Since $rD_x\ze=\ze'\om$, we need only estimate $\int\ze'\om\cdot\J\,d\mu$ by $|\J|\le CE$ after integration by parts as in Lemma~\ref{lem:flux-integration}.

Write $Q=f\om+g$, where $f=Q\cdot\om$ and $g\perp\om$.
For constants $c_1,c_2,c_3$ to be chosen, set
\begin{equation}\label{sphere}
 P_0=|\ang f|^2+(\divg)^2+c_1 f^2+2c_2 f\divg+c_3|g|^2.
\end{equation}
Let $\psi$ be a real spherical harmonic with eigenvalue $\la>0$ and $\norm{\psi}_{L^2(\bS^3)}=1$.
Taking $f=A\psi$ and $g=B\ang\psi/\sqrt\la$, we have $\divg=-B\sqrt\la\,\psi$ and $\int_{\bS^3}|g|^2\,d\om=B^2$.
Hence
\begin{align*}
 \int_{\bS^3}P_0\,d\om=(A,B)H(\la)(A,B)^{\mathrm{T}},
\end{align*}
where for $\la\ge0$ we set
\begin{align*}
 H(\la)=\begin{pmatrix}
 \la+c_1&-c_2\sqrt\la\\
 -c_2\sqrt\la&\la+c_3
 \end{pmatrix}.
\end{align*}

\begin{lemma}\label{lem:spherical}
Suppose that $H(\la)$ is positive semidefinite for every eigenvalue $\la$ of $-\De_{\bS^3}$.
Then for almost every $\ell$ we have $\int_{\bS^3}P_0\,d\om\ge0$.
\end{lemma}

\begin{proof}
Since $Q\in W^{1,2}_{\loc}(\R\ti\bS^3)$, we have $Q(\ell,\cdot)\in W^{1,2}(\bS^3)$ for almost every $\ell$. Fix such an $\ell$.
In view of the identity
\begin{align*}
 \int_{\bS^3}(f\divg-\ang f\cdot g)\,d\om
 =2\int_{\bS^3}f\divg\,d\om,
\end{align*}
we may apply~\cite[Lemma~2.10]{BDN} with $(\la_1,\ldots,\la_5)=(c_1,c_3,1,1,c_2)$.
We include the proof since we shall use the cases of equality in choosing $c_1,c_2,c_3$.

Let $\{\psi\}$ be an orthonormal basis of the orthogonal complement of the constants consisting of real spherical harmonics. For $-\De_{\bS^3}\psi=\la\psi$, set
\begin{align*}
 f_\psi=\int_{\bS^3} f\psi\,d\om,\qu
 g_\psi=\int_{\bS^3}g\cdot\fr{\ang\psi}{\sqrt\la}\,d\om.
\end{align*}
Since $\int_{\bS^3}\divg\,d\om=0$ and $\int_{\bS^3}\psi\divg\,d\om=-\sqrt\la\,g_\psi$, we obtain
\begin{align*}
 \int_{\bS^3}(\divg)^2\,d\om=\sum_\psi\la g_\psi^2,\qu
 \int_{\bS^3}f\divg\,d\om=-\sum_\psi\sqrt\la\, f_\psi g_\psi.
\end{align*}
Note that $c_1,c_3\ge0$ by $H(0)\ge0$. Hence we may omit the constant mode of $f$ in estimating $\int_{\bS^3}c_1f^2\,d\om$ from below.
Also, applying Bessel's inequality to the orthonormal system $\{\ang\psi/\sqrt\la\}$, we have
\begin{align*}
 c_3\int_{\bS^3}|g|^2\,d\om\ge c_3\sum_\psi g_\psi^2.
\end{align*}
Thus by Parseval's identity, we obtain
\begin{align*}
 \int_{\bS^3}P_0\,d\om
 &\ge\sum_\psi\{(\la+c_1)f_\psi^2-2c_2\sqrt\la\,f_\psi g_\psi+(\la+c_3)g_\psi^2\}\\
 &=\sum_\psi (f_\psi,g_\psi)H(\la)(f_\psi,g_\psi)^{\mathrm{T}}\ge0,
\end{align*}
where the sums are taken over the nonconstant modes.
\end{proof}

We now choose the coefficients in \eqref{sphere}.
For a moment, consider the limiting case $\theta=0$, where $X=Dv$ and $s=\nu$.
Let $\psi$ be a spherical harmonic of degree $j$ with $\norm{\psi}_{L^2(\bS^3)}=1$, and put $\la=j(j+2)$.
For the homogeneous harmonic polynomial $r^j\psi$, we have
\begin{align*}
 r^{-s}D_x(r^j\psi)=r^{j-1-s}(j\psi\om+\ang\psi).
\end{align*}
For $j\ge1$ and $0\le s\le1$, the right hand side is independent of $r$ precisely when $(j,s)=(1,0)$ or $(2,1)$.
As in~\cite[Section~3.3]{BDN}, we require equality in Lemma~\ref{lem:spherical} in both cases.
Since $f=j\psi$ and $g=\ang\psi$, equality holds in Bessel's inequality and we have
\begin{align*}
 \int_{\bS^3}P_0\,d\om=(j,\sqrt\la)H(\la)(j,\sqrt\la)^{\mathrm{T}}.
\end{align*}
For $H(\la)\ge0$, this integral vanishes if and only if
\begin{align*}
 j(\la+c_1)=c_2\la\qu \text{and} \qu \la+c_3=jc_2.
\end{align*}
Recalling that $\la=j(j+2)$, we obtain $c_1=(j+2)(c_2-j)$ and $c_3=j(c_2-j-2)$.
Taking $j=1,2$, we have $c_3=c_2-3=2(c_2-4)$, which gives $(c_1,c_2,c_3)=(12,5,2)$.
Hence
\begin{align*}
 P_0=|\ang f|^2+(\divg)^2+12f^2+10f\divg+2|g|^2.
\end{align*}
Observe that $\det H(\la)=(\la-3)(\la-8)$ vanishes at the first two positive eigenvalues and is positive elsewhere on the spectrum.
With this choice, $P_0$ has the same spherical integral as the canonical comparison of Behn, Diening, and Nowak~\cite[Lemma~2.11 and Corollary~3.5]{BDN}.

For $\theta,\nu>0$, we would like to make the determinant positive also at $\la=3,8$.
Let $c=(1+2\nu)/3$ and set
\begin{align*}
 P=cP_0+\fr{\theta\nu^2}{8}\left(d_1 f^2+2d_2 f\divg-d_3|g|^2\right).
\end{align*}
For $j=1$ and $\la=3$, the integral of the expression in parentheses is $T=d_1-6d_2-3d_3$ when $f=\psi$ and $g=\ang\psi$.
Setting $\kappa=\theta\nu^2/c$, we see that the coefficients in \eqref{sphere} for $P/c$ are
\begin{align*}
 (12,5,2)+\fr{\kappa}{8}(d_1,d_2,-d_3).
\end{align*}
For each eigenvalue $\la$ of $-\De_{\bS^3}$, the corresponding matrix is affine in $\kappa$ and positive semidefinite at $\kappa=0$.
Let us first consider $\kappa=1$ and $j=1,2$.
With respect to the basis $(1,\sqrt\la/j)^{\mathrm{T}},(0,1)^{\mathrm{T}}$, the matrices of the two quadratic forms are
\begin{align*}
 \fr18\begin{pmatrix}T&-\sqrt3(d_2+d_3)\\ -\sqrt3(d_2+d_3)&40-d_3\end{pmatrix}
 \qu\text{and}\qu
 \fr18\begin{pmatrix}T+d_3-2d_2&-\sqrt2(2d_2+d_3)\\ -\sqrt2(2d_2+d_3)&80-d_3\end{pmatrix},
\end{align*}
respectively. Here the first basis vector was chosen in the kernel at $\kappa=0$.
Thus both determinants are positive if and only if
\begin{align*}
 (40-d_3)T&>3(d_2+d_3)^2,\\
 (80-d_3)(T+d_3-2d_2)&>2(2d_2+d_3)^2.
\end{align*}
To simplify the expression for the flux in \eqref{flux}, we look for positive integers $d_2,d_3$.
As shown in Appendix~\ref{cylinder-app}, these inequalities together with the conditions imposed at $\nu=0,1$ in the interpolation argument leave only $d_2=2$ and $d_3=3$.
The two inequalities then reduce to $37T>75$ and $77(T-1)>98$, or equivalently $T>25/11$.
On the other hand, for the completion of squares we impose $T<39/16$.
Taking $T=7/3$, the fraction with the smallest denominator in this interval, we obtain $d_1=70/3$.
Thus
\begin{align*}
 P=cP_0+\theta\nu^2\left(\fr{35}{12}f^2+\fr12 f\divg-\fr38|g|^2\right).
\end{align*}

Denote by $D_\kappa(\la)$ the determinant of the matrix corresponding to $P/c$.
By direct computation, we have
\begin{align*}
 D_1(\la)&=(\la-3)(\la-8)+\fr{23-2\la}{96},\\
 D_1(3)&=\fr{17}{96},\qu D_1(8)=\fr7{96},\qu D_1'(8)=5-\fr1{48}.
\end{align*}
At $\la=0$ the diagonal entries are $12+35\kappa/12$ and $2-3\kappa/8$.
Thus, by continuity, we may take $\kappa_0>1$ sufficiently close to one so that both entries are positive and
\begin{align*}
 D_{\kappa_0}(3)>0,\qu D_{\kappa_0}(8)>0,\qu \text{and} \qu D_{\kappa_0}'(8)>0.
\end{align*}
Since $D_{\kappa_0}$ is a monic quadratic, it is increasing for $\la\ge8$.
As $3$ and $8$ are the first two positive eigenvalues, the matrix is positive definite on the whole spectrum at $\kappa_0$.
By linear interpolation with the matrix at $\kappa=0$, it is positive semidefinite on the spectrum for $0\le\kappa\le\kappa_0$.

Choose $\delta>0$ so that $(1+\delta)^2\le\kappa_0$.
Since $c=(1+2\nu)/3\ge\min\{1,\nu\}$ and $0<\nu\le1+\delta\theta$, we have
\begin{align*}
 \kappa=\fr{\theta\nu^2}{c}\le\max\{\nu,\nu^2\}\le(1+\delta)^2\le\kappa_0
\end{align*}
for $0<\theta\le1$. Applying Lemma~\ref{lem:spherical} to $P/c$, we obtain
\begin{align}\label{posP}
 \int_{\bS^3}P\,d\om\ge0\qu \text{for almost every }\ell.
\end{align}

Having estimated the spherical integral of $P$, we now determine the vector field $\J$.
For this purpose, we express $P$ in terms of $Q$ and $M$ and examine which terms can be canceled by adding a divergence.
Let $\rho=|Q|$, so that $Q=\rho e$.
We first work on $\{\rho>0\}$, where $v$ is smooth, and set
\begin{align}\label{eq:xi-q-sigma}
 \xi=\om\cdot M\om,\qu q=\om\cdot MQ,\qu \text{and} \qu
 \Si=\tr(M^2)-(\tr M)^2.
\end{align}
We shall use the identities
\begin{equation}\label{div}
\begin{aligned}
 \N(\rho^2\om)&=2(Q\cdot M\om-s\rho^2),\\
 \N(f^2\om)&=2f(\xi-s f),\\
 \N(fQ)&=f\tr M+q+\rho^2-(4+2s)f^2,\\
 \N(MQ-Q\tr M)&=\Si-(2+2s)(q-f\tr M),\\
 \N(\xi Q-q\om)&=\xi\tr M-\om\cdot M^2\om+2s q+Q\cdot M\om-(4+2s)f\xi.
\end{aligned}
\end{equation}
Observe that $\N(\phi\om)=\pa_\ell\phi$ and
\begin{align*}
 rD_xQ&=M-sQ\otimes\om,\qu rD_x\om=I-\om\otimes\om,\\
 rD_x f&=Q+M^{\mathrm{T}}\om-(1+s)f\om.
\end{align*}
The first two divergence identities follow by taking $\phi=\rho^2$ and $\phi=f^2$, respectively.
For the third one, we have
\begin{align*}
 \N(fQ)&=rD_x f\cdot Q+f\N Q\\
 &=\rho^2+q-(1+s)f^2+f\{\tr M-(3+s)f\}.
\end{align*}
For the last two identities, observe that the terms involving second derivatives of $X$ cancel.
Indeed, setting $J_X=DX\,X-X\dv X$, we have
\begin{align*}
 \dv J_X=\tr((DX)^2)-(\tr DX)^2
\end{align*}
as in Haarala and Sarsa~\cite[Lemma~3.1]{HS}.
For any smooth vector field $F$, we have
\begin{align*}
 \N F
 &=r^4\dv_x\{r^{-2-2s}(r^{2s-1}F)\}\\
 &=r^{2-2s}\dv_x(r^{2s-1}F)-(2+2s)\om\cdot F.
\end{align*}
Taking $F=MQ-Q\tr M$, we have $r^{2s-1}F=J_X$ and hence
\begin{align*}
 \N(MQ-Q\tr M)=\Si-(2+2s)(q-f\tr M).
\end{align*}
Next let $F=\xi Q-q\om$. Then
\begin{align*}
 r^{2s-1}F=X(\om\cdot DX\,\om)-\om(\om\cdot DX\,X).
\end{align*}
In taking the divergence, the terms involving $D^2X$ cancel since $D^2X[X,\om]=D^2X[\om,X]$.
Using $rD_x\om=I-\om\otimes\om$ and $r\dv_x\om=3$, we obtain
\begin{align*}
 r^{2-2s}\dv_x(r^{2s-1}F)
 &=\xi\tr M-\om\cdot M^2\om-3q\\
 &\qu+(Q-f\om)\cdot M\om+\om\cdot M(Q-f\om)\\
 &=\xi\tr M-\om\cdot M^2\om+Q\cdot M\om-2q-2f\xi.
\end{align*}
The last identity follows by subtracting $(2+2s)\om\cdot F=(2+2s)(f\xi-q)$.

We now express $P_0$ in terms of $Q$ and $M$.
Taking the tangential trace of $rD_xQ$ and recalling that $Q=f\om+g$, we obtain
\begin{align*}
 3f+\divg=\tr M-\xi.
\end{align*}
Moreover, $\ang f$ is the projection of $Q+M^{\mathrm{T}}\om$ onto $\om^\perp$. Hence
\begin{align*}
 |\ang f|^2=|Q+M^{\mathrm{T}}\om|^2-(f+\xi)^2.
\end{align*}
Substituting these identities in the expression for $P_0$, we have
\begin{align*}
 P_0&=|Q+M^{\mathrm{T}}\om|^2-(f+\xi)^2+(\tr M-\xi-3f)^2\\
 &\qu+12f^2+10f(\tr M-\xi-3f)+2(\rho^2-f^2)\\
 &=|M^{\mathrm{T}}\om|^2+(\tr M)^2-2\xi\tr M+2q+4f\tr M-6f\xi+3\rho^2-12f^2.
\end{align*}
To cancel $-2\xi\tr M$ we add $2\N(\xi Q-q\om)$ from \eqref{div}.
This introduces $2Q\cdot M\om$, which we cancel by subtracting $\N(\rho^2\om)$.
The coefficients of $f\xi$ and $\rho^2$ are now $-2(7+2s)$ and $3+2s$, respectively.
To cancel these two terms as well, we use the formulas for $\N(f^2\om)$ and $\N(fQ)$ and set
\begin{align*}
 \J_0=2(\xi Q-q\om)-\rho^2\om+(7+2s)f^2\om-(3+2s)fQ.
\end{align*}
In $P_0+\N\J_0$ the coefficient of $f^2$ also vanishes since $(3+2s)(4+2s)-2s(7+2s)=12$.
Noting that
\begin{align*}
 |M^{\mathrm{T}}\om|^2-2\om\cdot M^2\om=|(M-M^{\mathrm{T}})\om|^2-|M\om|^2,
\end{align*}
we obtain
\begin{equation}\label{basic}
\begin{aligned}
 P_0+\N\J_0&=-\cV+(2s-1)(q-f\tr M),\\
 \cV&\coloneqq |M\om|^2-|(M-M^{\mathrm{T}})\om|^2-(\tr M)^2.
\end{aligned}
\end{equation}

Since $Q=\rho e$, we have
\begin{align*}
 q-f\tr M=\rho\,\om\cdot(Me-e\tr M).
\end{align*}
This expression is linear in $\rho$ and has no fixed sign. In Section~\ref{interp} we shall let $\nu\downarrow0$ with $\nu\rho$ fixed. Thus we want the coefficient of $q-f\tr M$ to vanish at $\nu=0$.
By \eqref{div}, this coefficient at $\nu=0$ is $-2$ in $\N(MQ-Q\tr M)$, whereas it is $-1/3$ in $c(P_0+\N\J_0)$.
Subtracting $(1-\nu)\N(MQ-Q\tr M)/6$ leaves \eqref{basic} unchanged at $\nu=1$ and gives the coefficient
\begin{align}\label{fac}
 (2s-1)c+(2+2s)(1-\nu)/6=\nu\{b(1+\nu)-1\},
\end{align}
where we used $s=b\nu$.

To see how to choose the coefficient of $\rho^2\om$, let $\theta=0$ and $\nu=1$ for a moment.
Then $s=c=1$ and $M$ is symmetric with trace zero.
Hence, by \eqref{basic},
\begin{align*}
 P_0+\N\J_0+\fr12\N(\rho^2\om)
 &=-|M\om|^2+Q\cdot M\om+(Q\cdot M\om-\rho^2)\\
 &=-|M\om-Q|^2.
\end{align*}

For $\theta,\nu>0$, let us first keep $d_1,d_2,d_3$ arbitrary.
Since $|g|^2=\rho^2-f^2$ and $\divg=\tr M-\xi-3f$, we have
\begin{align*}
 \fr8{\theta\nu^2}(P-cP_0)
 =2d_2 f(\tr M-\xi)-d_3\rho^2+(d_1-6d_2+d_3)f^2.
\end{align*}
Using \eqref{div} to cancel the terms in $f\xi$ and $\rho^2$, we obtain
\begin{align*}
 &\fr8{\theta\nu^2}(P-cP_0)+\N(d_2 f^2\om+d_3 fQ)\\
 &\qu=(2d_2+d_3)f\tr M+d_3q+\{T-2s(d_2+d_3)\}f^2.
\end{align*}
Let $z=e\cdot\om$ and $Z=z^2$, so that $f=\rho z$.
Recalling that $d_2=2$ and $d_3=3$, we allow the coefficients of $MQ-Q\tr M$ and $fQ$ to depend on $Z$ and set
\begin{equation}\label{flux}
\begin{aligned}
 \J&=c\J_0+\fr{\nu}{4}\{1+\nu(1-2\theta/3)\}\rho^2\om
   -\left(\fr{1-\nu}{6}+\fr{\theta\nu}{8}(1+Z)\right)(MQ-Q\tr M)\\
 &+\fr{\theta\nu^2}{8}\{2f^2\om+(3+Z)fQ\}.
\end{aligned}
\end{equation}
As shown in Appendix~\ref{cylinder-app}, replacing $1+Z$ by $1$ would leave one transverse component uncontrolled at $\theta=\nu=Z=1$.

\begin{remark*}
Let $D_{\mathrm{can}}$ denote the canonical comparison of Behn, Diening, and Nowak~\cite[Corollary~3.5]{BDN}.
In their identity~(3.9) the radial flux on the unit sphere is $f\tr M-q$.
Since the tangential columns of $M$ are those of $\ang Q$, we have
\begin{align*}
 |\ang Q|^2&=|M|^2-|M\om|^2,\\
 |\operatorname{curl}_{\bS}g|^2&=\tfrac12|M-M^{\mathrm{T}}|^2-|(M-M^{\mathrm{T}})\om|^2.
\end{align*}
Since $\tfrac12|M-M^{\mathrm{T}}|^2=|M|^2-\tr(M^2)$, the difference of the two quantities is $\Si-\cV$.
Hence
\begin{align*}
 D_{\mathrm{can}}(Q)=\Si-\cV-3(q-f\tr M).
\end{align*}
Combining \eqref{div} and \eqref{basic}, we obtain
\begin{align*}
 D_{\mathrm{can}}(Q)-\N(MQ-Q\tr M)
 &=-\cV+(2s-1)(q-f\tr M)\\
 &=P_0+\N\J_0.
\end{align*}
We may therefore replace $P_0$ and $\J_0$ by $D_{\mathrm{can}}(Q)$ and $Q\tr M-MQ$, respectively, without changing $P+\N\J$.
\end{remark*}

In differentiating the coefficients of $\J$ in \eqref{flux}, we need only estimate $\rho rD_x Z$ as $\rho\ra0$. Indeed, each term containing $Z$ has a factor $Q$ or $f$. Recall that $Z=z^2$ and $f=\rho z$.
Since $rD_x\rho=M^{\mathrm{T}}e-s\rho\om$, we have
\begin{align*}
 \rho rD_x z=rD_x f-zrD_x\rho=\rho(e-z\om)+M^{\mathrm{T}}(\om-ze).
\end{align*}
Thus $\rho r|D_x Z|=2|z|\rho r|D_x z|\le C(\rho+|M|)$.
In fact, substituting $Q=\rho e$, we can write the sum of the two terms involving $D_x Z$ obtained by differentiating \eqref{flux} as
\begin{align*}
 \fr{\theta\nu}{8}\,\rho rD_x Z\cdot\{(\nu f+\tr M)e-Me\},
\end{align*}
which is bounded in absolute value by $C(\rho+|M|)^2\le CE$.
Applying \eqref{div} to the remaining terms, we obtain
\begin{align*}
 |\J|\le C\rho(\rho+|M|)\qu \text{and} \qu |\N\J|\le CE.
\end{align*}

We extend $\J$ and the expression for $\N\J$ by zero on $\{\rho=0\}$.
The next lemma justifies integration by parts across this set.

\begin{lemma}\label{lem:flux-integration}
For every $\ze\in C_c^\infty(\R)$, we have
\begin{align*}
 \int\ze\N\J\,d\mu=-\int\ze'\,\om\cdot\J\,d\mu.
\end{align*}
\end{lemma}

\begin{proof}
Let $\chi$ be a smooth function on $[0,\infty)$ with $0\le\chi\le1$, equal to zero on $[0,1]$ and to one on $[2,\infty)$.
Since $\rho$ is continuous, $\ze\chi(\rho/\ep)$ has compact support in $\{\rho>0\}$.
Integrating by parts, we obtain
\begin{align*}
 \int\ze\chi(\rho/\ep)\N\J\,d\mu
 &=-\int\ze'\chi(\rho/\ep)\om\cdot\J\,d\mu\\
 &\qu-\int\ze\,\fr{\chi'(\rho/\ep)}{\ep}\J\cdot rD_x\rho\,d\mu.
\end{align*}
The last integral is taken over $\{\ep<\rho<2\ep\}\cap\operatorname{supp}\ze$. On this set we have
\begin{align*}
 \fr{|\J\cdot rD_x\rho|}{\ep}
 &\le C\fr{\rho}{\ep}(\rho+|M|)(|M|+s\rho)\le CE.
\end{align*}
Hence the absolute value of this integral is at most
\begin{align*}
 C_{\ze,\chi}\int_{\{\ep<\rho<2\ep\}\cap\operatorname{supp}\ze}E\,d\mu\ra0
 \qu\text{as }\ep\ra0
\end{align*}
by \eqref{eng} and the dominated convergence theorem.
Since $|\J|+|\N\J|\le CE$ and both $\J$ and $\N\J$ vanish on $\{\rho=0\}$, we may let $\ep\ra0$ in the other two integrals by the same theorem.
\end{proof}

Set $\G=-(P+\N\J)$.
The following lemma reduces the energy estimate to a pointwise lower bound for $\G$.
We shall prove this bound in Section~\ref{interp}.

\begin{lemma}\label{lem:finite-cylinder}
Suppose that \eqref{posP} holds for almost every $\ell$ and that for some $c_{p,\nu}>0$,
\begin{align}\label{target}
 \G\ge c_{p,\nu}E\qu \text{almost everywhere}.
\end{align}
Then for every $R>0$,
\begin{align*}
 \int_{|\ell|\le R} E\,d\mu\le C_{p,\nu}\int_{R<|\ell|<R+1} E\,d\mu.
\end{align*}
In particular, $E=0$ almost everywhere.
\end{lemma}

\begin{proof}
Choose $\ze\in C_c^\infty(\R)$ with $0\le\ze\le1$ and $|\ze'|\le2$ such that $\ze=1$ on $|\ell|\le R$ and $\ze=0$ on $|\ell|\ge R+1$.
By \eqref{posP}, $\int\ze P\,d\mu\ge0$.
Hence \eqref{target} and Lemma~\ref{lem:flux-integration} give
\begin{align*}
 c_{p,\nu}\int_{|\ell|\le R} E\,d\mu
 &\le\int\ze\G\,d\mu=-\int\ze P\,d\mu-\int\ze\N\J\,d\mu\\
 &\le\int\ze'\,\om\cdot\J\,d\mu\le C\int_{R<|\ell|<R+1}E\,d\mu,
\end{align*}
where we used $|\J|\le CE$.
It follows from \eqref{eng} that the right hand side is bounded independently of $R$. Thus $\int E\,d\mu<\infty$.
Letting $R\ra\infty$ in the above inequality, we now obtain
\begin{equation*}
 c_{p,\nu}\int_{\R\ti\bS^3}E\,d\mu
 \le C\lim_{R\ra\infty}\int_{R<|\ell|<R+1}E\,d\mu=0. \qedhere
\end{equation*}
\end{proof}

\section{Coercivity by interpolation}\label{interp}

In this section, we prove \eqref{target} by reducing $\G$ to a quadratic form in six variables and interpolating first in $\nu$ and then in $\theta$.
For a related block decomposition and interpolation in the weight, see~\cite[Lemma~3.7 and the proof of Proposition~3.8]{BDN}.

At a point where $Dv\ne0$, choose an orthonormal basis with first vector $e$ such that $\om=(z,y,0,0)$, where $y^2+z^2=1$.

Write the lower right $2\ti2$ block of $M$ as $\tau I_2+B$, where $B=B^{\mathrm{T}}$ and $\tr B=0$.
Let $\widehat M$ be obtained from $M$ by replacing $B$ by zero.
Since $e$ and $\om$ lie in the plane spanned by the first two basis vectors, this substitution leaves $\tr M$, $Me$, $M\om$, $M^{\mathrm{T}}e$ and $M^{\mathrm{T}}\om$ unchanged.
In particular, $D_x Z$ is unchanged.
Thus, by \eqref{div}, $B$ enters $\G$ only through $\Si$ in \eqref{eq:xi-q-sigma}.
Noting that
\begin{align*}
 \Si(M)-\Si(\widehat M)=2\tau\tr B+\tr(B^2)=|B|^2,
\end{align*}
we obtain from \eqref{flux}
\begin{align}\label{eq:trace-free}
 \G(M)=\G(\widehat M)+\la|B|^2\qu \text{and} \qu E(M)=E(\widehat M)+|B|^2,
\end{align}
where
\begin{align*}
 \la=\fr{1-\nu}{6}+\fr{\theta\nu}{8}(1+Z)
 &\ge \fr{\theta}{8}+(1-\nu)\left(\fr16-\fr{\theta}{8}\right)\\
 &\ge \theta\left(\fr18-\fr{\delta}{6}\right)>0
\end{align*}
for $0<\nu\le1+\delta\theta$ and $\delta<3/4$.
We may therefore set $B=0$.

For $i=3,4$, changing the sign of the $i$th basis vector changes the sign of $(M_{i1},M_{i2})$ and leaves $\G$ invariant.
Thus neither pair has mixed terms with the other variables.
Moreover, interchanging the last two basis vectors, we see that the two pairs give rise to the same quadratic form.
Hence it suffices to consider the case $M_{41}=M_{42}=0$.

Write $Y=(k,j,0)^{\mathrm{T}}$, $h=S_{11}$, $m=S_{12}$ and $d=-\tr S=-h-2\tau$.
Note that $M^{\mathrm{T}}(\om-ze)=y(k,h,m,0)^{\mathrm{T}}$.
By the block form in Section~\ref{low} and the formula for $D_x z$ following \eqref{flux}, we obtain
\begingroup
\setlength{\arraycolsep}{4pt}
\begin{align}\label{frame}
 M=\begin{pmatrix}
 bd&ak&aj&0\\ k&h&m&0\\ j&m&-(d+h)/2&0\\0&0&0&-(d+h)/2
 \end{pmatrix},
 \qu \rho rD_x z=(y(y\rho+k),y(h-z\rho),ym,0)^{\mathrm{T}}.
\end{align}
\endgroup

Set $\si=\nu\rho$. We regard $\G$ as a quadratic form in $d,h,k,j,m,\si$. We keep these six variables and $y,z$ fixed as $\nu$ and $\theta$ vary.
By \eqref{eq:power-coeff}, the first row of $M$ is affine in $\theta$, while the other rows are independent of $\theta$.
To see why we take $\si$ in place of $\rho$, observe that
\begin{align*}
 q-f\tr M=\rho\{bzd+yk-z(b-1)d\}=\rho(zd+yk).
\end{align*}
Thus the term in $P+\N\J$ with coefficient \eqref{fac} is
\begin{align*}
 \nu\{b(1+\nu)-1\}(q-f\tr M)=\{b(1+\nu)-1\}\si(zd+yk).
\end{align*}
For the term proportional to $\rho^2\om$ on the first line of \eqref{flux}, we first factor out $\{1+\nu(1-2\theta/3)\}/4$. Since $s=b\nu$, we have
\begin{align*}
 \nu\N(\rho^2\om)=2\si\,e\cdot M\om-2b\si^2.
\end{align*}
As we shall see in \eqref{redG}--\eqref{Lcoeff}, no negative powers of $\nu$ occur in $\G=-(P+\N\J)$ after substituting $\rho=\si/\nu$.
In fact, $\G$ is affine in $\nu$ and at most quadratic in $\theta$.
Writing $G_i(\theta)=\G(i,\theta)$ for $i=0,1$, we have
\begin{align}\label{aff}
 \G(\nu,\theta)=(1-\nu)G_0(\theta)+\nu G_1(\theta).
\end{align}
Here $G_0$ is obtained by letting $\nu\downarrow0$ in the coefficients with $\si$ fixed, although $\si=\nu|Q|\le\nu$ for the solution $v$.

If $0<\nu\le1$, then \eqref{aff} is a convex combination and it suffices to estimate $G_0$ and $G_1$ from below.
For $1<\nu\le1+\delta\theta$, we have
\begin{align*}
 \G=\nu G_1(\theta)-(\nu-1)G_0(\theta),\qu 0<\nu-1\le\delta\theta.
\end{align*}
In this case we need a uniform upper bound for $G_0$ and a lower bound of order $\theta$ for $G_1$.

To estimate $G_1$, recall that at $\theta=0$ we have
\begin{align*}
 G_1(0)=|M\om-\si e|^2
 =(yk+zd-\si)^2+(zk+yh)^2+(zj+ym)^2.
\end{align*}
If the last two coefficients of $G_1(\theta)$ in the basis $(1-\theta)^2,2\theta(1-\theta),\theta^2$ were positive definite, we would obtain the desired estimate.
However, the middle coefficient can be negative.
For any affine function $L$ of $\theta$, we have
\begin{align*}
 L(\theta)^2=(1-\theta)^2L(0)^2+2\theta(1-\theta)L(0)L(1)+\theta^2L(1)^2.
\end{align*}
Subtracting $L(\theta)^2$ changes the middle coefficient by $-L(0)L(1)$.
Taking $L(0)=yk+zd-\si$, we still have $G_1(0)-L(0)^2\ge0$.
We shall therefore estimate $G_1(\theta)-L(\theta)^2$, where $L(\theta)=yk+(1-\kappa_L\theta)(zd-\si)$ for some $\kappa_L$ to be chosen.

For instance, take $y=k=1$, $\si=2$ and $z=h=d=j=m=0$ in the unrestricted quadratic form.
Then $L(0)=-1$ and $L(1)=2\kappa_L-1$.
By \eqref{major}, the coefficients of $G_1(\theta)$ and $G_1(\theta)-L(\theta)^2$ in the above basis are
\begin{align*}
 (1,-\tfrac1{12},\tfrac7{16})\qu \text{and} \qu
 (0,2\kappa_L-\tfrac{13}{12},\tfrac7{16}-(1-2\kappa_L)^2),
\end{align*}
respectively.
Taking $\kappa_L=5/8$, we have $L(1)=1/4$ in this example and the second triple becomes $(0,1/6,3/8)$.
This suggests taking $L(1)=yk+\tfrac38(zd-\si)$ in general. Thus we set
\begin{align}\label{eq:Ax}
 \cA(\theta)=G_1(\theta)-\{yk+(1-5\theta/8)(zd-\si)\}^2,\qu
 \cA_{\mathrm{mid}}=\cA(0)+\tfrac12\cA'(0).
\end{align}
Then $\cA(0)=(zk+yh)^2+(zj+ym)^2$ and $\cA_{\mathrm{mid}}$ is the middle coefficient in the expansion
\begin{align}\label{eq:Asplit}
 \cA(\theta)=(1-\theta)^2\cA(0)+2\theta(1-\theta)\cA_{\mathrm{mid}}+\theta^2\cA(1).
\end{align}
The following lemma shows that this choice gives the required positivity in all six variables.

\begin{lemma}\label{lem:cyl}
For every $y,z$ with $y^2+z^2=1$, the form $G_0$ is concave in $\theta$ on $[0,1]$.
Moreover, $G_0(0)$, $G_0(1)$, $\cA_{\mathrm{mid}}$ and $\cA(1)$ are positive definite in $(d,h,k,j,m,\si)$.
\end{lemma}

We defer the proof to Appendix~\ref{cylinder-app}.

\begin{lemma}\label{lem:coercivity}
There exists an absolute constant $\delta>0$ such that \eqref{target} holds for all $2<p\le4$ and $0<\nu\le1+\delta \theta$.
\end{lemma}

\begin{proof}
In the coordinates of \eqref{frame}, let $E_\si=d^2+h^2+k^2+j^2+m^2+\si^2$.
By Lemma~\ref{lem:cyl}, the four forms below have a common positive lower bound $m_0$ on the compact set $\{y^2+z^2=E_\si=1\}$. Thus by homogeneity we have
\begin{align*}
 \min\{G_0(0),G_0(1),\cA_{\mathrm{mid}},\cA(1)\}\ge m_0 E_\si
\end{align*}
whenever $y^2+z^2=1$. Moreover, $G_0(\theta)$ is bounded above on the same compact set uniformly in $\theta\in[0,1]$. Hence, by concavity,
\begin{align*}
 m_0E_\si\le(1-\theta)G_0(0)+\theta G_0(1)\le G_0(\theta)\le M_0 E_\si
\end{align*}
for some $M_0>0$.
Using \eqref{eq:Ax}, \eqref{eq:Asplit} and $\cA(0)\ge0$, we also obtain
\begin{align*}
 G_1(\theta)&\ge\cA(\theta)\ge2\theta(1-\theta)\cA_{\mathrm{mid}}+\theta^2\cA(1)\\
 &\ge m_0\theta(2-\theta)E_\si\ge m_0\theta E_\si.
\end{align*}
This includes $p=4$, where $\theta=1$ and only $\cA(1)$ enters \eqref{eq:Asplit}.

For $0<\nu\le1$, it follows from \eqref{aff} that
\begin{align*}
 \G\ge m_0(1-\nu+\nu\theta)E_\si\ge m_0\theta E_\si.
\end{align*}
On the other hand, if $1<\nu\le1+\delta\theta$, we have $0<\nu-1\le\delta\theta$.
Using the upper bound for $G_0$, we obtain
\begin{align*}
 \G\ge\{m_0\nu\theta-M_0(\nu-1)\}E_\si\ge(m_0-\delta M_0)\theta E_\si.
\end{align*}
Thus, choosing $\delta\le3/8$ so that $\delta M_0\le m_0/2$, we have $\G\ge\tfrac12m_0\theta E_\si$ in both cases.
For the matrix in \eqref{frame}, taking $d=h=k=\si=0$ in this inequality gives the lower bound $\tfrac12m_0\theta(j^2+m^2)$ for the contribution of $(j,m)$.
By symmetry, the same estimate holds for $(M_{41},M_{42})$.
Since neither pair has mixed terms with the other variables, we have
\begin{align*}
 \G(\widehat M)&\ge\tfrac12m_0\theta(E_\si+M_{41}^2+M_{42}^2),\\
 |\widehat M|^2+\si^2
 &=b^2d^2+h^2+\tfrac12(d+h)^2+\si^2\\
 &\qu+(1+a^2)(k^2+j^2+M_{41}^2)+2(m^2+M_{42}^2)\\
 &\le C(E_\si+M_{41}^2+M_{42}^2),
\end{align*}
where we used $1\le a\le9/4$ and $3/4\le b\le1$.
Since $\delta\le3/8$, we have $\la\ge\theta(1/8-\delta/6)\ge\theta/16$.
Hence, by \eqref{eq:trace-free} and $\si=\nu|Q|$, we obtain
\begin{align*}
 \G(M)&\ge\G(\widehat M)+\tfrac{\theta}{16}|B|^2\\
 &\ge c_0\theta(|M|^2+\si^2)\ge c_0\theta\min\{1,\nu^2\}E
\end{align*}
for some absolute constant $c_0>0$.
Since $\theta,\nu>0$, we obtain \eqref{target} wherever $Dv\ne0$.
On $\{Dv=0\}$, we have almost everywhere
\begin{align*}
 Q=0,\qu M=0,\qu\text{and}\qu \ang Q=M(I-\om\otimes\om)=0.
\end{align*}
Thus $P=E=0$ almost everywhere on this set. Recalling the extension of $\N\J$ by zero, we obtain \eqref{target} also on $\{Dv=0\}$ up to a set of measure zero.
\end{proof}

\begin{proof}[Completion of the proof of Proposition~\ref{liou}]
By Section~\ref{sec:tests}, the conclusion holds for $p\ge4$ whenever $0<c_*\le\e/2$.
Choose $\delta>0$ so that \eqref{posP} and the estimate in Lemma~\ref{lem:coercivity} hold, and take $0<c_*\le\min\{\e/2,\delta/2\}$ in \eqref{alpha}.

Suppose that $2<p\le4$ and that a nonaffine entire $p$-harmonic function satisfies \eqref{rig}.
By Lemma~\ref{lem:normalized-limit}, there exists a function $v$ satisfying \eqref{normv} for some $0<\ga\le\be$.
As in Section~\ref{low}, we have $0<\nu=(p-1)\ga\le1+\delta\theta$ by the choice of $c_*$.
Hence \eqref{posP} and \eqref{target} hold, and Lemma~\ref{lem:finite-cylinder} gives $E=0$ almost everywhere.
In particular, $|Dv|^a=r^s|Q|=0$ almost everywhere.
By continuity, $Dv\equiv0$, which contradicts $\max_{\overline B_1}|Dv|=1$ in \eqref{normv}.
\end{proof}

Theorems~\ref{thm} and~\ref{growth} now follow from Section~\ref{reduction}.

\appendix
\section{The three displacements}\label{couple}

We return to the notation of Section~\ref{sec:choice} and prove Lemma~\ref{lem:disp} for $p\ge4$.
Until the last step, we use $g_\e=g+\e/(p-1)$ in \eqref{eq:weight} and let $e=s+2d$ and $J=1-d^2-2dh$.
Let $a=p-1$, so that $\tau=1/(a-1)$, and recall that $b=(a_y-a_x)/(a_x+a_y)$.
We first choose $\xi,\eta,c$ so that the covariance conditions in Lemma~\ref{lem:second-variation} are satisfied.
After computing the contribution of the three displacements to \eqref{2v}, we shall choose $R$.

\subsection*{Matching the covariances}

Once $\xi$ and $\eta$ are chosen, the last three components of $\ze=(1-t)\xi+t\eta+ce_1$ are determined. We can still prescribe $\ze_1$ by choosing $c$.
Recall from \eqref{directions} that $(h_x,h_y,h_z)=(1+d,d-1,h)$.
Since $H/a_x-H/a_y=2b$, the definition of $V$ gives
\begin{align*}
 V=(1-t)(-h_x\xi_1+v\xi_2)-t(-h_y\eta_1+v\eta_2)-b(-h\ze_1+v\ze_2).
\end{align*}
We shall use the same random sign for $\xi_2,\eta_2$, and $\ze_2$ and choose the weights so that its coefficient in $V$ vanishes.

For $i\in\{x,y,z\}$, set
\begin{align*}
 k_i=\fr{h_i^2+v^2}{h_i^2+av^2}
 \qu \text{and} \qu b_i=\fr{(a-1)h_i v}{h_i^2+av^2}.
\end{align*}
By the definition of $\cA(P_i)$, we have
\begin{align*}
 \cA(P_i)_{22}=\fr1{k_i}\qu \text{and} \qu
 \cA(P_i)_{12}=-\fr{b_i}{k_i}.
\end{align*}
Since $\det\cA(P_i)=a$ and $\cA(P_i)$ is the identity on the last two coordinates, we obtain
\begin{align*}
 k_i\cA(P_i)=
 \begin{pmatrix}b_i^2+ak_i^2&-b_i\\-b_i&1\end{pmatrix}\oplus k_i I_2.
\end{align*}
We shall use the identities
\begin{align*}
 vb_i=h_i(1-k_i) \qu \text{and} \qu h_i b_i=v(ak_i-1).
\end{align*}

Let $\rho$ and $\si$ be two independent symmetric signs.
The first block of $k_i\cA(P_i)$ is the covariance matrix of $(-b_i\rho+\sqrt a\,k_i\si,\rho)$.
In particular, the variance of the second component is one.
We take $(1-t)\xi_2=\theta_x\rho$, $t\eta_2=\theta_y\rho$, and $\ze_2=\rho$.
Then $\ze_2=(1-t)\xi_2+t\eta_2$ if and only if $\theta_x+\theta_y=1$.
Since $h_i b_i+v=avk_i$, the coefficient of $\rho$ in $V$ is
\begin{align*}
 av(\theta_x k_x-\theta_y k_y-bk_z).
\end{align*}
Thus we take $\theta_x+\theta_y=1$ and $\theta_xk_x-\theta_yk_y=bk_z$, which give
\begin{align*}
 \theta_x=\fr{k_y+bk_z}{k_x+k_y}
 \qu \text{and} \qu \theta_y=\fr{k_x-bk_z}{k_x+k_y}.
\end{align*}
It follows from $0<h\le1-d\le1+d$ in Lemma~\ref{lem:weight} that $1/a\le k_z\le k_y\le k_x\le1$.
Hence both weights are positive as $|b|<1$.

We reverse the sign of $\si$ at $z$ and set
\begin{align*}
 (1-t)(\xi_1,\xi_2)&=\theta_x(-b_x\rho+\sqrt a\,k_x\si,\rho),\\
 t(\eta_1,\eta_2)&=\theta_y(-b_y\rho+\sqrt a\,k_y\si,\rho),\\
 (\ze_1,\ze_2)&=(-b_z\rho-\sqrt a\,k_z\si,\rho).
\end{align*}
Observe that changing the sign of $\si$ at $z$ leaves the covariance at $z$ unchanged.
Since $c=\ze_1-(1-t)\xi_1-t\eta_1$, taking $-\si$ in place of $\si$ at $z$ increases $\E c^2$ by
\begin{align*}
 a\{(k_z+\theta_x k_x+\theta_y k_y)^2-(k_z-\theta_x k_x-\theta_y k_y)^2\}
 =4ak_z(\theta_x k_x+\theta_y k_y).
\end{align*}
Since $M>0$, this decreases the term $-M\E c^2$ in \eqref{2v}.

Let $\al_i=\sqrt{k_i}$. For $j=3,4$, let $\om_j$ be a pair of independent symmetric signs.
We take $\om_3,\om_4$ independent of each other and of $\rho,\si$.
For $u_j,v_j\in\R^2$ with $|u_j|=\theta_x\al_x$ and $|v_j|=\theta_y\al_y$, set
\begin{align*}
 (1-t)\xi_j=u_j\cdot\om_j\qu \text{and} \qu t\eta_j=v_j\cdot\om_j.
\end{align*}
Then $\E\ze_j^2=\E\big[((u_j+v_j)\cdot\om_j)^2\big]=|u_j+v_j|^2$.
Thus, by varying the angle between $u_j$ and $v_j$, we can achieve $\E\ze_j^2=k_z$ if and only if
\begin{align*}
 |\theta_x\al_x-\theta_y\al_y|\le\al_z\le\theta_x\al_x+\theta_y\al_y.
\end{align*}
The upper bound follows from $\al_z\le\al_y\le\al_x$ and $\theta_x+\theta_y=1$.

To prove the lower bound, we first show that $\al_x-\al_y\le\al_z$.
Observe that
\begin{align*}
 \fr{\al_i^2}{h_i^2}=\fr{1+v^2/h_i^2}{h_i^2+av^2}
\end{align*}
is decreasing in $|h_i|$. Since $h\le1-d\le1+d$, we have
\begin{align*}
 \al_y\ge\fr{1-d}{1+d}\al_x \qu \text{and} \qu \al_z\ge\fr{h}{1+d}\al_x.
\end{align*}
By \eqref{eq:gconditions}, $g_\e(s)\le s/2+\e/a$.
Hence $2d\le s+2\e/a$, or equivalently $3d\le h+2\e/a$.
Using $\al_x\le1$ and $4\e/a\le1/\sqrt a\le\al_z$, we obtain
\begin{align*}
 \al_x-\al_y\le\fr{2d}{1+d}\al_x
 \le\tfrac23\al_z+\fr{4\e}{3a}\le\al_z.
\end{align*}
On the other hand, by the choice of $\theta_x,\theta_y$ and $|b|\le1$, we have
\begin{align*}
 (\al_x^2+\al_y^2)|\theta_x\al_x-\theta_y\al_y|
 &=|-\al_x\al_y(\al_x-\al_y)+b\al_z^2(\al_x+\al_y)|\\
 &\le\al_x\al_y(\al_x-\al_y)+\al_z^2(\al_x+\al_y).
\end{align*}
Since $\al_x-\al_y\le\al_z\le\al_y$, we have
\begin{align*}
 &\al_z(\al_x^2+\al_y^2)-\al_x\al_y(\al_x-\al_y)-\al_z^2(\al_x+\al_y)\\
 &\qu=(\al_y-\al_z)\{\al_x(\al_z-\al_x+\al_y)+\al_y\al_z\}\ge0.
\end{align*}
Thus $|\theta_x\al_x-\theta_y\al_y|\le\al_z$, as desired.

The displacements have mean zero and finite support. Since the last two components are independent of each other and of the first two, we obtain
\begin{align*}
 \E[(1-t)^2\xi\otimes\xi]&=\theta_x^2 k_x\cA(P_x),\\
 \E[t^2\eta\otimes\eta]&=\theta_y^2 k_y\cA(P_y),\\
 \E[\ze\otimes\ze]&=k_z\cA(P_z).
\end{align*}

\subsection*{Bounds for the transverse variances}

Let $(w_x,w_y,w_z)=(\theta_x,\theta_y,-1)/k_z$.
Since $\theta_x+\theta_y=1$, we have $\sum_i w_i=0$. We define $k$ in Lemma~\ref{lem:disp} by
\begin{align*}
 k=\sum_iw_i k_i=\theta_x\fr{k_x-k_z}{k_z}+\theta_y\fr{k_y-k_z}{k_z}.
\end{align*}
Using $k_z\le k_y\le k_x$ and $(1+d)^2-h^2=(1-s)(1+e)$, we obtain
\begin{align}\label{eq:K}
 0\le k=\fr{\theta_xk_x+\theta_yk_y}{k_z}-1
 \le\fr{k_x}{k_z}-1
 =\fr{(a-1)(1-s)(1+e)v^2}{(h^2+v^2)\{(1+d)^2+av^2\}}.
\end{align}
It follows from \eqref{eq:K} that
\begin{align*}
 (1+2s)k&\le(a-1)(1-s),\\
 \{v^2+h^2+\tau(1+e)^2\}k&\le(1-s)(1+e).
\end{align*}
When $v=0$, both hold since $k=0$.
For $v>0$, dividing the denominator by $v^2$ and using $1+d+h=1+e$, we obtain
\begin{align*}
 \fr{(h^2+v^2)\{(1+d)^2+av^2\}}{v^2}
 &=(1+d+\sqrt a\,h)^2+\{\sqrt a\,v-(1+d)h/v\}^2\\
 &=(1+e)^2+(a-1)(h^2+v^2)+\{v-(1+d)h/v\}^2.
\end{align*}
Since $\sqrt a\ge3/2$ and $e+h=2s+3d$, we have
\begin{align*}
 (1+d+\sqrt a\,h)^2
 &\ge(1+e+h/2)^2\\
 &\ge(1+e)(1+e+h)\ge(1+e)(1+2s),
\end{align*}
which gives the first inequality.
For the second one, we drop the last square in the second expansion and divide by $a-1$.
In particular, since $e=h+d\le1$, we obtain
\begin{align*}
 v^2k^2\le2(1-s)k\le k^2+(1-s)^2\le k^2+1-s.
\end{align*}

\subsection*{Evaluation of the second variation}

To compute the terms in \eqref{2v}, let
\begin{align*}
 B=\sum_i w_i b_i\qu \text{and} \qu D=-\sum_i w_i h_i k_i.
\end{align*}
Since $\theta_x k_x-\theta_y k_y=bk_z$, it follows from \eqref{eq:K} that
\begin{align*}
 D=h-\fr{\theta_xk_x-\theta_yk_y}{k_z}
      -d\fr{\theta_xk_x+\theta_yk_y}{k_z}
   =h-b-d(1+k)=s-b-dk.
\end{align*}
For the first two coordinates we have
\begin{equation}\label{plane}
\begin{aligned}
 \chi_2/k_z&=(D-vB)\rho,& c/k_z&=B\rho-\sqrt a(k+2)\si,\\
 V/k_z&=-\sqrt a(1+k+be)\si,& S/k_z&=avk\rho-\sqrt a(e+b+dk)\si.
\end{aligned}
\end{equation}
Indeed, $D-vB=-\sum_i w_i h_i$ since $vb_i=h_i(1-k_i)$.
The coefficient of $\rho$ in $V$ vanishes by the choice of $\theta_x,\theta_y$.
To compute its coefficient in $S$, observe that
\begin{align*}
 S=\chi_1+hc=h\ze_1-(1-t)h_x\xi_1-th_y\eta_1.
\end{align*}
Thus the coefficient of $\rho$ in $S/k_z$ is
\begin{align*}
 \sum_i w_i h_i b_i=v\sum_i w_i(ak_i-1)=avk
\end{align*}
since $\sum_i w_i=0$. For the coefficients of $\si$, we use
\begin{align*}
 2\theta_x k_x=k_z(1+k+b) \qu \text{and} \qu 2\theta_y k_y=k_z(1+k-b).
\end{align*}

For each of the two remaining coordinates $j=3,4$ we claim that
\begin{align}\label{trans}
 \fr{\E \chi_j^2}{k_z^2}
 =D^2+(1+\tau)(av^2+J)k^2+\tau(v^2+J)B^2.
\end{align}
Since $\ze_j=(1-t)\xi_j+t\eta_j$ and $\chi_j=2t(1-t)(\eta_j-\xi_j)$, we have
\begin{align*}
 \fr{\E\chi_j^2}{k_z^2}
 &=\fr{4t(1-t)^2\E\xi_j^2+4(1-t)t^2\E\eta_j^2-4t(1-t)\E\ze_j^2}{k_z^2}\\
 &=4t k_xw_x^2+4(1-t)k_yw_y^2-4t(1-t)k_zw_z^2.
\end{align*}
Let $\Pi(X)=\prod_i(X-h_i)$. Observe that $h_x-h_y=2$, $h_x-h_z=2t$, and $h_z-h_y=2(1-t)$.
Hence $\Pi'(h_x)=4t$, $\Pi'(h_y)=4(1-t)$, and $\Pi'(h_z)=-4t(1-t)$.
Thus we may write the left hand side of \eqref{trans} as
\begin{align*}
 \fr{\E\chi_j^2}{k_z^2}=\sum_i\Pi'(h_i)k_iw_i^2.
\end{align*}

We verify the resulting identity for any $w$ with $\sum_iw_i=0$, where $k=\sum_iw_ik_i$, $B=\sum_iw_ib_i$, and $D=-\sum_iw_ih_ik_i$.
Both sides are quadratic forms on the plane spanned by $(1,0,-1)$ and $(0,1,-1)$.
Hence it suffices to verify the identity for these two vectors and their difference $(1,-1,0)$, which determines the mixed term.

For any permutation $(i,m,n)$ of $(x,y,z)$, take $w_i=1$, $w_m=-1$, and $w_n=0$.
By the definitions of $k_i$ and $b_i$, we have
\begin{align*}
 (k,B)&=(k_i-k_m,b_i-b_m)\\
 &=\fr{(a-1)v(h_i-h_m)}{(h_i^2+av^2)(h_m^2+av^2)}
     \big(v(h_i+h_m),av^2-h_i h_m\big).
\end{align*}
Using
\begin{align*}
 av^2(h_i+h_m)^2+(av^2-h_i h_m)^2=(h_i^2+av^2)(h_m^2+av^2),
\end{align*}
we obtain
\begin{align*}
 ak^2+B^2&=\fr{(a-1)^2v^2(h_i-h_m)^2}{(h_i^2+av^2)(h_m^2+av^2)},\\
 (h_i-h_m)(vB-h_n k)
 &=\fr{(a-1)v^2(h_i-h_m)^2(av^2+J)}{(h_i^2+av^2)(h_m^2+av^2)}\\
 &=\tau(av^2+J)(ak^2+B^2),
\end{align*}
where we used $J=-h_i h_m-h_n(h_i+h_m)$ in computing $vB-h_n k$.
On the other hand, $-D=h_i k_i-h_m k_m=h_i-h_m-vB$ gives
\begin{align*}
 \Pi'(h_i)k_i+\Pi'(h_m)k_m
 &=(h_i-h_m)(-D-h_n k)\\
 &=D^2-v^2 B^2+(h_i-h_m)(vB-h_n k).
\end{align*}
Combining these identities and using $a\tau=1+\tau$, we obtain \eqref{trans}.

We compute the terms in \eqref{2v} independent of $S,V$, and $R$.
By \eqref{plane} and $\E(\rho\si)=0$, we have $\E(c\rho)=k_z B$. Hence
\begin{align*}
 \fr{\E(\chi_2^2+2vc\chi_2)}{k_z^2}
 &=(D-vB)^2+2vB(D-vB)=D^2-v^2B^2,\\
 \fr{\E c^2}{k_z^2}&=a(k+2)^2+B^2.
\end{align*}
Combining these identities with \eqref{trans} for $j=3,4$ and dividing by $a$, we obtain
\begin{align*}
 -M(k+2)^2+\fr{3D^2}{a}+2\{(1+\tau)v^2+\tau J\}k^2
\end{align*}
plus a multiple of $B^2$.
The coefficient of $B^2$ is
\begin{align}\label{eq:cv}
 \fr{2\tau(v^2+J)-v^2-M}{a}
 =-\fr{(1-2\tau)(v^2+J)+M-J}{a}\le0.
\end{align}
Here $2\tau\le1$ since $p\ge4$, and $M\ge J>0$ by Lemma~\ref{lem:weight}.
Hence the term in $B^2$ can be dropped even for $p=4$, in which case its coefficient is $-(M-J)/a$.

\subsection*{Choice of \texorpdfstring{$R$}{R} and the upper bound}

Set $L=1+k$ and $(\tilde S,\tilde V,\tilde R)=-\si(S,V,R)/(\sqrt a\,k_z)$.
By \eqref{plane}, we have
\begin{align*}
 \tilde S=e+b+dk-\sqrt a\,vk\rho\si \qu \text{and} \qu \tilde V=L+be.
\end{align*}
After division by $ak_z^2$, the remaining terms in \eqref{2v} are given by
\begin{align*}
 \E\big[\be\tilde S^2+(1+\be)\mathcal Q(\tilde S,\tilde V,\tilde R)\big].
\end{align*}
Let $q=e-\mu\tilde R$. Then $\tilde V-\mu b\tilde R=L+bq$.
Observe that
\begin{align*}
 (L+bq)^2-(q+bL)^2=(1-b^2)(L^2-q^2).
\end{align*}
Since we may choose $R$ separately for each variation, we take $\tilde R-\tilde S=q+bL$, interchanging $L$ and $q$ in $L+bq$.
More precisely, setting $U=e+bL$, we take
\begin{align*}
 \tilde R=\fr{\tilde S+U}{1+\mu}.
\end{align*}
Since $(1+\mu)(q+bL)=U-\mu\tilde S$, we obtain
\begin{align*}
 (1-\mu)\mathcal Q(\tilde S,\tilde V,\tilde R)
 &=\mu(q+bL)^2+(L+bq)^2\\
 &=\fr{(U-\mu\tilde S)^2}{1+\mu}+(1-b^2)(L^2-q^2).
\end{align*}
Since $\be<\mu$ and $\mathcal Q\ge0$, we may estimate $(1+\be)\mathcal Q$ from above by $(1+\mu)\mathcal Q$.
Using $(1+\mu)q=e-\mu(bL+\tilde S)$ and the identity
\begin{align*}
 \mu\tilde S^2+\fr{(U-\mu\tilde S)^2}{1-\mu}
 =U^2+\fr{\mu}{1-\mu}(U-\tilde S)^2,
\end{align*}
we conclude that
\begin{equation}\label{cs-mean}
\begin{aligned}
 &\be\tilde S^2+(1+\be)\mathcal Q(\tilde S,\tilde V,\tilde R)\\
 &\qu\le U^2+\fr{\mu}{1-\mu}(U-\tilde S)^2+\fr{1+\mu}{1-\mu}(1-b^2)L^2\\
 &\qquad\qu-(\mu-\be)\tilde S^2-\fr{1-b^2}{1-\mu^2}\{e-\mu(bL+\tilde S)\}^2.
\end{aligned}
\end{equation}

We now replace $\mu$ by $1/a$ in the positive terms of \eqref{cs-mean}.
By the hypotheses of Lemma~\ref{lem:disp}, $|a\mu-1|\le\e$ and $\mu<1/2$.
Recalling that $\tau=1/(a-1)$, we have
\begin{align*}
 \fr12\left|\fr{1+\mu}{1-\mu}-(1+2\tau)\right|
 =\left|\fr{\mu}{1-\mu}-\tau\right|
 =\tau\fr{|a\mu-1|}{1-\mu}\le2\tau\e.
\end{align*}
The independent symmetric signs $\rho,\si$ satisfy $\E(\rho\si)=0$. Hence, by $U-\tilde S=k(b-d+\sqrt a\,v\rho\si)$, we obtain
\begin{align*}
 \E[(U-\tilde S)^2]=k^2\{(b-d)^2+av^2\}.
\end{align*}
Hence, using $L^2\le2(1+k^2)$ and $a\tau\le3/2$, we can bound the error in the expectation by
\begin{align*}
 &2\tau\e\,\E[(U-\tilde S)^2]+4\tau\e(1-b^2)L^2\\
 &\qu\le C\e(1+v^2)k^2+\fr{C_0\e}{a}(1-b^2)
\end{align*}
for some absolute constants $C,C_0$.
By the estimate for $v^2k^2$ following \eqref{eq:K}, the first term on the right hand side is bounded by $C\e(k^2+1-s)$.

To estimate the second term, let $\bar S=\E\tilde S=e+b+dk$.
By Jensen's inequality and $\mu-\be\ge\e/(2a)$, the two negative terms in \eqref{cs-mean} reduce the upper bound by at least
\begin{align*}
 \fr{\e}{2a}\bar S^2+(1-b^2)\{e-\mu(bL+\bar S)\}^2.
\end{align*}
Since $a\ge3$, we can absorb $C_0\e(1-b^2)/a$ if
\begin{align*}
 \bar S^2>2C_0(1-b^2)\qu \text{or} \qu
 \{e-\mu(bL+\bar S)\}^2>C_0\e/3.
\end{align*}
At $s=1$ and $d=k=\e=0$, the two quantities to be estimated are
\begin{align*}
 \bar S=1+b\qu \text{and} \qu e-\mu(bL+\bar S)=1-\mu(1+2b).
\end{align*}
For $|b|\le1$ and $0\le\mu\le1/3$, the latter vanishes only at $(b,\mu)=(1,1/3)$, where $\bar S=2$.
Thus at least one of the two strict inequalities holds at every point of this compact set.
Since $2d\le1-s$ and $\mu\le(1+\e)/3$, the same is true for $\e\le\e_0$ and $k^2+1-s\le\delta$ for some absolute constants $0<\e_0<1/10$ and $\delta>0$.
Indeed, otherwise we could let $\e$ and $k^2+1-s$ tend to zero along a sequence for which both inequalities fail and obtain a contradiction by passing to a subsequence of $(b,\mu)$.
If $k^2+1-s>\delta$, then
\begin{align*}
 \fr{C_0\e}{a}(1-b^2)\le\fr{C_0\e}{3\delta}(k^2+1-s).
\end{align*}

Combining these estimates for \eqref{cs-mean} with the terms preceding \eqref{eq:cv}, we obtain
\begin{align*}
 0\le{}&-M(k+2)^2+\fr{3D^2}{a}+2\tau Jk^2+U^2+\tau(b-d)^2k^2\\
 &+(1+2\tau)(1-b^2)L^2+3(1+\tau)v^2k^2+C\e(k^2+1-s).
\end{align*}
Here the two transverse coordinates contribute $2(1+\tau)v^2k^2$, and $\tau\E(U-\tilde S)^2$ contributes $a\tau v^2k^2$ to the terms involving $v$.
Since $a\tau=1+\tau$, their sum is $3(1+\tau)v^2k^2$.
To estimate this term, observe that
\begin{align*}
 (1+\tau)\{h^2+\tau(1+e)^2\}
 &=\{h+\tau(1+e)\}^2+\tau(1+e-h)^2\\
 &=\{h+\tau(1+e)\}^2+\tau(1+d)^2.
\end{align*}
Thus, by the second inequality following \eqref{eq:K}, we obtain
\begin{align*}
 (1+\tau)v^2k\le(1+\tau)(1-s)(1+e)
 -[\{h+\tau(1+e)\}^2+\tau(1+d)^2]k.
\end{align*}
Let $F_b^{(\e)}$ be given by \eqref{eq:Tb} with $g_\e$ in place of $g$.
Multiplying this bound by $3k\ge0$ and using $D=s-b-dk$, $U=e+b(1+k)$ and $L=1+k$, we obtain
\begin{align*}
 F_b^{(\e)}(k)\le C\e(k^2+1-s).
\end{align*}

For this $k$ the first inequality in \eqref{eq:upper} has already been proved.
To prove the second one, we keep $b$ and $k$ fixed and denote for a moment by $d_\e$ the function corresponding to $g_\e$.
Then
\begin{align*}
 d_\e-d=(1-s^2)\fr{\e}{a}\qu \text{and} \qu
 (1-s^2)(d_\e'-d')=-2s(d_\e-d).
\end{align*}
Thus $d,h,e,M$, and $J$ change by at most $C\e(1-s)$.
Since $|b|\le1$ and $\tau\le1/2$, it follows from \eqref{eq:Tb} that
\begin{align*}
 |F_b^{(\e)}(k)-F_b(k)|\le C\e(1-s)(1+k)^2\le 2C\e(k^2+1-s).
\end{align*}
This proves \eqref{eq:upper}.\qed

\section{The lower bound for \texorpdfstring{$F_b(k)$}{F\_b(k)}}\label{sub:square}

In this appendix we prove \eqref{eq:lower} in Lemma~\ref{lem:admissible-bound} for every $k\ge0$.
Subtracting the right hand side of \eqref{eq:lower} with $c=0$ from $F_b(k)$, we obtain a quadratic polynomial in $k$.
It suffices to bound this polynomial from below by $c(k^2+1-s)$ for some absolute constant $c>0$.

Let $x=3/(p-1)$. Since $p\ge4$, we have $0<2\tau\le x=3\tau/(1+\tau)\le1$.
We first collect the terms involving $b$.
For the coefficient of $k^2$, observe that
\begin{align*}
 2\tau b^2-\tau(b-d)^2-xd^2
 =\tau(b+d)^2+(1-x)d^2-(1+2\tau)d^2.
\end{align*}
We leave $-(1+2\tau)d^2k^2$ in the polynomial.
For the constant and linear terms, we subtract their values at $b=1$.
Using $\tau(p-6)=1-4\tau$, we obtain the following expression in addition to the polynomial independent of $b$.
\begin{align*}
 &\{\tau(b+d)^2+(1-x)d^2\}k^2+2(1-b)(2+x-6\tau)dk\\
 &\qu+2(1-b)(1-x)s+(1-b^2)(x-2\tau).
\end{align*}
Since $2\tau\le x\le1$, we have $2+x-6\tau=2(1-2\tau)+x-2\tau\ge0$.
Thus each term is nonnegative for $|b|\le1$ and $k\ge0$.

The coefficient of $k$ in the remaining polynomial is
\begin{align*}
 4M-2(1+e)-(1-s)\{3(1+\tau)(1+e)+2xd+4\tau(1-3s/5)\}.
\end{align*}
To estimate the linear term from below, we first rewrite the term $3\{h+\tau(1+e)\}^2k^2$ in \eqref{eq:Tb}.
Let $A=h+\tau(1+e)-\ell$, where $\ell>0$ will be chosen below.
Since
\begin{align*}
 3\{h+\tau(1+e)\}^2=3A^2+6\ell A+3\ell^2,
\end{align*}
we complete the square with $3A^2k^2$ and write the polynomial as
\begin{align*}
 3\{Ak-(1-s)B/3\}^2+Pk^2+2(1-s)Qk+(1-s)R
\end{align*}
for some $B$ to be determined. Comparing the coefficients, we obtain
\begin{equation}\label{pqrform}
\begin{aligned}
 P&=M-1-2\tau(1+J)+3\tau(1+d)^2-(1+2\tau)d^2+6\ell A+3\ell^2,\\
 Q&=AB-\fr{1+e-2M}{1-s}-\tfrac32(1+\tau)(1+e)-xd-2\tau(1-3s/5),\\
 R&=\fr{4M-(1+e)^2}{1-s}-(x+B^2/3)(1-s)-2s/25.
\end{aligned}
\end{equation}
Since $k\ge0$, it suffices to choose $\ell$ and $B$ so that $P,R\ge c>0$ and $Q\ge0$.

Observe that $P$ is independent of $B$ and $x$ and is affine in $\tau$.
Thus we can first choose $\ell$ by considering $P$ at the two endpoints.
For $i=0,1$, the subscript $i$ denotes evaluation at $x=2\tau=i$, where $i=0$ is understood as the limit $p\to\infty$.
Using $h=s+d$ and $e=s+2d$ in \eqref{pqrform}, we obtain
\begin{align*}
 P_0&=M-J-2de+6\ell h-3\ell^2,\\
 P_1&=12\ell-3\ell^2-\tfrac12+M-J+3d-9\ell(1-s)+d(12\ell-d/2).
\end{align*}
By \eqref{eq:profile} and \eqref{eq:MJ}, we have
\begin{align*}
 M-J&=\fr{2(1-s)^2(5-s^2)}{25(1+s)^2},\\
 M-J+3d-\fr{2(1-s)}5&=\fr{2s^2(1-s)(9+s)}{25(1+s)^2},
\end{align*}
where the identities hold at $s=0$ by continuity.
Letting $s\uparrow1$ in $P_1$, we see that $12\ell-3\ell^2>1/2$ is necessary for a uniform positive lower bound.
On the other hand, by the second identity we have
\begin{align*}
 M-J+3d-9\ell(1-s)\ge(2/5-9\ell)(1-s).
\end{align*}
Thus $9\ell\le2/5$ suffices for the nonnegativity of the left hand side.
Together with the necessary condition above, this gives $1/24<\ell\le2/45$.
Taking $\ell=1/23$, the only reciprocal of an integer in this interval, we have
\begin{align*}
 12\ell-3\ell^2-\fr12=\fr{17}{1058}>0.
\end{align*}
Moreover, $1+s-5s(1-s)=(1-2s)^2+s^2\ge0$ implies $d\le2/25$.
As $d\le s$ and $h=s+d$, we obtain
\begin{align*}
 \fr d2<12\ell\qu\text{and}\qu 2de=2d(h+d)\le3dh\le\fr6{25}h.
\end{align*}
It follows that
\begin{align*}
 P_1&\ge12\ell-3\ell^2-\tfrac12>0,\\
 P_0&\ge\tfrac2{25}(1-s)^2+(6\ell-6/25)h-3\ell^2\\
 &\ge\tfrac1{50}\{(1-s)^2+s\}-3\ell^2
 \ge\tfrac3{200}-3\ell^2>0,
\end{align*}
where we used $h\ge s$ and $(1-s)^2+s\ge3/4$.
Since $P=(1-2\tau)P_0+2\tau P_1$, we obtain a uniform positive lower bound for $P$.

We now choose $B$ affine in $x$ so that $Q\ge0$ and $R$ has a uniform positive lower bound.
Write $B=(1-x)B_0+xB_1$.
To determine $B_0$ and $B_1$, observe that
\begin{align*}
 Q_0(1/3)&=(\tfrac25-\ell)B_0-\tfrac{32}{25},\\
 Q_1(0)&=(\tfrac12-\ell)B_1-\tfrac{29}{20},\\
 R_i(0)&=\tfrac{23}{5}-i-B_i^2/3 \qu \text{for }i=0,1.
\end{align*}
Thus the conditions $Q_0(1/3),Q_1(0)\ge0$ and $R_0(0),R_1(0)>0$ give
\begin{align*}
 \fr{32/25}{2/5-\ell}\le B_0<\sqrt{69/5}\qu \text{and} \qu
 \fr{29/20}{1/2-\ell}\le B_1<\sqrt{54/5}.
\end{align*}
The only multiples of $1/5$ in these intervals are $18/5$ and $16/5$, respectively.
We therefore take $B_0=18/5$, $B_1=16/5$, and hence $B=(18-2x)/5$.

For this choice of $B$, it suffices to show that $Q_0,Q_1\ge0$.
Indeed, using $x\tau=3\tau-x$ in \eqref{pqrform}, we obtain
\begin{align*}
 Q-(1-2\tau)Q_0-2\tau Q_1
 &=(x-2\tau)\{2(1+d+\ell)/5-d\}\\
 &=\tfrac15(x-2\tau)(2+2\ell-3d)\ge0,
\end{align*}
where the last inequality follows from $x\ge2\tau$ and $d\le2/25$.
To estimate $Q_0$, we expand about $s=1/3$.
Letting $u=3s-1$, we have by \eqref{eq:profile} and \eqref{pqrform}
\begin{align*}
 50(1+s)^2 Q_0
 &=\tfrac4{23}(1+s)^2+(3s-1)(23s^2+8s-7)\\
 &=\tfrac4{23}(1+s)^2+\tfrac19\{(69s+47)u^2-16u\}.
\end{align*}
The right hand side is positive since $47u^2-16u\ge-64/47$ and $4/23>64/(9\cdot47)$.
At $p=4$, we have
\begin{align*}
 100Q_1=15-320\ell+\fr{s(231s^2+198s+31)}{(1+s)^2}>0.
\end{align*}
Consequently, $Q\ge0$.

Finally, by our choice of $B$, we have
\begin{align*}
 R-R_1&=(1-s)\{1-x+(B_1^2-B^2)/3\}\\
 &=(1-s)(1-x)(4x+7)/75\ge0.
\end{align*}
On the other hand, by direct computation,
\begin{align*}
 75(1+s)^2R_1
 &=(16s+7)(4s-1)^2+14s^2-12s+7\\
 &=(16s+7)(4s-1)^2+14(s-3/7)^2+31/7.
\end{align*}
Since $1+s\le2$, we obtain a uniform positive lower bound for $R$.
This completes the proof of \eqref{eq:lower}.\qed

\section{Quadratic forms on the cylinder}\label{cylinder-app}

We prove Lemma~\ref{lem:cyl} by expressing $\G$ in the coordinates of \eqref{frame}.
Recall that $a=1+5\theta/4$, $b=1-\theta/4$, and $\si=\nu\rho$.

Recall that $Q=\rho e$ and $f=\rho z$. By \eqref{frame}, we have $\tr M=(b-1)d$ and
\begin{align*}
 q=\rho\,\om\cdot Me=\rho(bzd+yk)\qu \text{and} \qu
 Q\cdot M\om=\rho\,e\cdot M\om=\rho(bzd+ayk).
\end{align*}
Thus we obtain
\begin{equation}\label{coordinates}
\begin{aligned}
 q-f\tr M&=\rho(zd+yk) \qu \text{and} \qu Me-e\tr M=(d,k,j,0)^{\mathrm{T}},\\
 \rho r D_x z\cdot(Me-e\tr M)&=\rho(y^2d-zyk)+y\{(d+h)k+jm\},\\
 \Si&=(2b-1)d^2+h^2+(d+h)^2/2+2m^2+2a(k^2+j^2).
\end{aligned}
\end{equation}

Let
\begin{align*}
 V_0=1+\nu(1-2\theta/3) \qu \text{and} \qu
 \mathcal R=(1+Z)\Si+2zy\{(d+h)k+jm\}.
\end{align*}
We claim that
\begin{align}\label{redG}
\G=c\cV+\fr{1-\nu}{6}\Si+\fr{\theta\nu}{8}\mathcal R
        -\si(L_dzd+L_kyk)+\Pi\si^2.
\end{align}
The coefficients of the terms involving $\si$ are given by
\begin{equation}\label{Lcoeff}
\begin{aligned}
 L_d&=b(1+\nu)-1+\tfrac{1}{2} b V_0
       +\tfrac{\theta}{8}\{4Z+\nu[(12+4Z)b-7-Z]\},\\
 L_k&=b(1+\nu)-1+\tfrac{1}{2} a V_0
       +\tfrac{\theta}{8}\{2+4Z+\nu(2b+3)(1+Z)\},\\
 \Pi&=\tfrac{1}{2} b V_0-\tfrac{\theta Z}{8}\{16/3-10s-(6+2s)Z\}.
\end{aligned}
\end{equation}
To verify \eqref{redG}, recall that $\G=-(P+\N\J)$.
By \eqref{div}, \eqref{basic}, \eqref{fac}, and \eqref{coordinates}, we have
\begin{align*}
 &-c(P_0+\N\J_0)+\fr{1-\nu}{6}\N(MQ-Q\tr M)\\
 &\qu=c\cV+\fr{1-\nu}{6}\Si-\{b(1+\nu)-1\}\si(zd+yk),
\end{align*}
where we used $\nu(q-f\tr M)=\si(zd+yk)$.
Moreover, by \eqref{div} and $s=b\nu$, we obtain
\begin{align*}
 -\N\left(\fr{\nu}{4}V_0\rho^2\om\right)
 &=-\fr{\nu V_0}{2}(Q\cdot M\om-s\rho^2)\\
 &=-\fr{V_0}{2}\si(bzd+ayk)+\fr{bV_0}{2}\si^2.
\end{align*}

Since $Z=z^2$ and $f=\rho z$, we have $rD_xZ\cdot(fQ)=2Z\rho(y^2\rho+yk)$.
Adding $\N(ZfQ)$ to the right hand side of the identity preceding \eqref{flux} with $(d_2,d_3)=(2,3)$, we collect the terms in $Z\rho^2$ by using
\begin{align*}
 \tfrac73-10s+1+2y^2-(4+2s)Z=\tfrac{16}3-10s-(6+2s)Z.
\end{align*}
It follows that
\begin{align*}
 &P-cP_0+\fr{\theta\nu^2}{8}\N\{2f^2\om+(3+Z)fQ\}\\
 &\qu=\fr{\theta\nu^2}{8}\bigl\{(7+Z)f\tr M+(3+Z)q+2Z\rho yk\\
 &\qquad\qquad\qquad\quad{}+Z[16/3-10s-(6+2s)Z]\rho^2\bigr\}.
\end{align*}
On the other hand, since $MQ-Q\tr M=\rho(Me-e\tr M)$, we have by \eqref{coordinates}
\begin{align*}
 rD_x Z\cdot(MQ-Q\tr M)=2z\rho(y^2d-zyk)+2zy\{(d+h)k+jm\}.
\end{align*}
Hence
\begin{align*}
 \N((1+Z)(MQ-Q\tr M))
 =\mathcal R-2\rho\{[2Z+s(1+Z)]zd+[1+2Z+s(1+Z)]yk\}.
\end{align*}
We multiply this identity by $\theta\nu/8$ and subtract the expression obtained above for $P-cP_0$ plus the divergence of the last line of the flux.
In combining these two expressions, we use $s=b\nu$ and the identities
\begin{align*}
 2b(1+Z)+(7+Z)(b-1)+(3+Z)b&=(12+4Z)b-7-Z,\\
 2b(1+Z)+(3+Z)+2Z&=(2b+3)(1+Z).
\end{align*}
These identities give the corresponding coefficients in $L_d$ and $L_k$, respectively. Collecting also the terms in $\si^2$, we obtain \eqref{redG}.

Note that $\Si$ and $\mathcal R$ are affine in $\theta$, while $\cV$ is at most quadratic in $\theta$.
Since $s=b\nu$, it follows from \eqref{redG}--\eqref{Lcoeff} that $\G$ is affine in $\nu$ and at most quadratic in $\theta$ for fixed $\si$.

\subsection{The limiting form \texorpdfstring{$G_0$}{G\_0}}

At $\nu=0$, the only term in \eqref{redG} which may be quadratic in $\theta$ is $\cV/3$.
By \eqref{frame}, the first component of $M\om$ is $zd+yk+\theta(5yk-zd)/4$, while the other components are independent of $\theta$.
Moreover,
\begin{align*}
 |(M-M^{\mathrm{T}})\om|^2=\fr{25\theta^2}{16}(k^2+Zj^2)
 \qu \text{and} \qu \tr M=-\fr{\theta d}{4}.
\end{align*}
Thus, by $y^2+z^2=1$, the coefficient of $\theta^2$ in $G_0$ is
\begin{align*}
  \fr1{48}\big\{(5yk-zd)^2-25(k^2+Zj^2)-d^2\big\}
 =-\fr1{48}\big\{(yd+5zk)^2+25Zj^2\big\}.
\end{align*}
Hence $G_0(\theta)\ge(1-\theta)G_0(0)+\theta G_0(1)$ for $0\le\theta\le1$.
It remains to prove the positive definiteness of $G_0(0)$ and $G_0(1)$.

If $\theta=0$, then $M=M^{\mathrm T}$, $\tr M=0$ and $zd+yk=e\cdot M\om$. Hence
\begin{align*}
 G_0(0)&=\fr13|M\om|^2+\fr16|M|^2-\fr{\si}2 e\cdot M\om+\fr{\si^2}2\\
 &=\fr14|M\om-\si e|^2+\fr1{12}|M\om|^2+\fr16|M|^2+\fr{\si^2}4\\
 &\ge\fr16|M|^2+\fr{\si^2}4.
\end{align*}
This proves the positive definiteness of $G_0(0)$.

At $\theta=1$, the first component of $M\om$ is $\tfrac34(zd+3yk)$.
We shall use its square to estimate the mixed terms involving $\si$.
By \eqref{redG}, we have
\begin{align*}
 G_0(1)={}&\fr{\cV}{3}+\fr{\Si}{6}
 -2\si\bigl\{(\tfrac{1}{16}+\tfrac{Z}{4})zd+(\tfrac{9}{16}+\tfrac{Z}{4})yk\bigr\}\\
 &+(\tfrac{3}{8}-\tfrac{2}{3}Z+\tfrac{3}{4}Z^2)\si^2.
\end{align*}
Since $|(M-M^{\mathrm{T}})\om|^2=25(k^2+Zj^2)/16$ and $\tr M=-d/4$, completing the square in $h$ on the last line of \eqref{coordinates} gives
\begin{align*}
 \fr{\cV}{3}+\fr{\Si}{6}
 ={}&\tfrac{3}{16}(zd+3yk)^2+\tfrac{17}{144}d^2+\tfrac{11}{48}(k^2+j^2)
       +\tfrac14(h+d/3)^2\\
 &+\tfrac13\{(zk+yh)^2+(zj+ym)^2+m^2\}+\tfrac{25}{48}y^2j^2.
\end{align*}
We first complete the square in $zd+3yk$ to obtain $\tfrac{3}{16}(zd+3yk-\si)^2$.
The remaining terms involving $\si$ are
\begin{align*}
 -\fr{\si}{2}\{(Z-\tfrac12)zd+Zyk\}
 +(\tfrac{3}{16}-\tfrac23 Z+\tfrac34 Z^2)\si^2.
\end{align*}
To complete the squares in $d$ and $k$, we write
\begin{align*}
 \tfrac{17}{144}d^2+\tfrac{11}{48}k^2
 =\tfrac1{144}(d^2+k^2)+\tfrac19d^2+\tfrac29k^2.
\end{align*}
Using the last two terms to complete the squares and dropping the terms in $(zk+yh)^2$, $(zj+ym)^2$, and $y^2j^2$, we obtain
\begin{align*}
 G_0(1)\ge{}&\tfrac{3}{16}(zd+3yk-\si)^2
 +\bigl\{d/3-\tfrac34(Z-\tfrac12)z\si\bigr\}^2+2(k/3-\tfrac38 Zy\si)^2\\
 &+\left\{\tfrac{3}{32}(5+3y^2)(Z-\tfrac12)^2+\tfrac{5}{384}Z\right\}\si^2\\
 &+\tfrac1{144}(d^2+k^2)+\tfrac{11}{48}j^2+\tfrac14(h+d/3)^2+\tfrac13 m^2.
\end{align*}
Here we used $Z+y^2=1$ to write the coefficient of $\si^2$ in the second line as
\begin{align*}
 &\tfrac{3}{16}-\tfrac23 Z+\tfrac34 Z^2
 -\tfrac9{16}Z(Z-\tfrac12)^2-\tfrac9{32}Z^2y^2\\
 &\qu=\tfrac3{32}(5+3y^2)(Z-\tfrac12)^2+\tfrac5{384}Z>0.
\end{align*}
Indeed, $Z$ and $Z-1/2$ cannot vanish simultaneously.
Since the last line of the lower bound is positive definite in the other five variables, $G_0(1)$ is positive definite.

To see how the above computation restricts the choice of $d_1,d_2$, and $d_3$, let these coefficients vary in the definition of $P$ following Lemma~\ref{lem:spherical}.
At the same time, we replace $2f^2\om+(3+Z)fQ$ in \eqref{flux} by $d_2f^2\om+(d_3+Z)fQ$.
Consider the identity preceding \eqref{flux}. With $\si=\nu\rho$ fixed, we have
\begin{align*}
 \nu^2 f\tr M\ra0,\qu \nu^2 q\ra0,\qu \text{and} \qu
 \nu^2 f^2=Z\si^2
\end{align*}
as $\nu\downarrow0$. Since $s=b\nu\ra0$, the only contribution of $d_1,d_2,d_3$ to $G_0(1)$ is $-TZ\si^2/8$, where $T=d_1-6d_2-3d_3$.
Hence the coefficient $5/384$ of $Z\si^2$ in the lower bound for $G_0(1)$ becomes
\begin{align*}
 \fr5{384}-\fr18(T-7/3)=\fr18(39/16-T).
\end{align*}
We impose $T<39/16$ to keep this coefficient positive.
Note also that if $y=z=1/\sqrt2$, $k=1$, $\si=2\sqrt2$, and $d=h=j=m=0$, then $G_0(1)=(3-T)/2-1/96$.
Thus $T\ge3$ is impossible.

For $G_1(1)$, take $y=z=1/\sqrt2$, $d=\sqrt2$, $\si=1$, and $h=k=j=m=0$.
Then $f\tr M=-1/4$, $q=3/4$, and $f^2=1/2$.
Hence the computation leading to \eqref{redG} gives the necessary condition
\begin{align*}
 0<16G_1(1)=(5d_2+d_3)/2-13/4-T.
\end{align*}
For positive integers $d_2$ and $d_3$, it follows from the two determinant inequalities in Section~\ref{sph} and $T<39/16$ that
\begin{align*}
 3(d_2+d_3)^2&<(40-d_3)T<40\cdot39/16<108,\\
 2d_2&<d_3+T<d_3+3,
\end{align*}
where $d_3<40$ by the positivity of the second diagonal entry at $\la=3$.
The first inequality gives $d_2+d_3\le5$. By the second one, $3d_2<d_2+d_3+3\le8$, and hence $d_2\le2$.
If $d_2=1$, it follows from the first inequality and $G_1(1)>0$ that
\begin{align*}
 \fr{3(d_3+1)^2}{40}<T
 &<\fr{d_3+1}{2}-\fr54\\
 &=\fr{(d_3+1)^2}{20}-\fr{(d_3-4)^2}{20}
 \le\fr{(d_3+1)^2}{20},
\end{align*}
which is a contradiction.
Thus $d_2=2$. Since $4<d_3+T<d_3+3$ and $d_2+d_3\le5$, we have $2\le d_3\le3$.
For $d_3=2$, the second determinant inequality gives $T>2+12/13>39/16$.
Therefore, $d_2=2$ and $d_3=3$.
We shall verify the remaining positivity assertions for $T=7/3$.

\subsection{The two forms obtained from \texorpdfstring{$G_1$}{G\_1}}

The square in \eqref{eq:Ax} is independent of $m$ and $j$.
It follows from \eqref{redG} that the terms involving $m$ and $j$ in both $G_1(\theta)$ and $\cA(\theta)$ are given by
\begin{align*}
(zj+ym)^2-(a-1)^2Zj^2+\tfrac{\theta}{4}\{(1+Z)(m^2+aj^2)+zyjm\}.
\end{align*}
Observe that at $\theta=Z=1$ we have $y=0$ and $a=9/4$.
If we replace $1+Z$ by $1$ in the coefficient of $MQ-Q\tr M$ in \eqref{flux}, the coefficient of $j^2$ at this point becomes
\begin{align*}
 1-(a-1)^2+a/4=1-25/16+9/16=0.
\end{align*}
Thus we would lose positive definiteness in the $j$ direction.

With respect to $(m,j)$, the matrices of $\cA_{\mathrm{mid}}$ and $\cA(1)$ are given by
\begin{align*}
 \fr1{16}\begin{pmatrix}18-14Z&17zy\\17zy&2+18Z\end{pmatrix}
 \qu \text{and} \qu
 \fr1{16}\begin{pmatrix}20-12Z&18zy\\18zy&9\end{pmatrix},
\end{align*}
respectively.
Their upper left entries are positive, as are their respective determinants
\begin{align*}
 \fr{37Z^2+7Z+36}{256} \qu \text{and} \qu \fr{9\{(3Z-2)^2+1\}}{64}.
\end{align*}
Thus both matrices are positive definite.

Since there are no mixed terms between $(m,j)$ and $(h,d,k,\si)$, it remains to consider the case $m=j=0$.
By \eqref{redG} with $\nu=1$, the restriction of $G_1(\theta)$ to $(h,d,k,\si)$ is
\begin{equation}\label{major}
\begin{aligned}
 &(bzd+ayk)^2+(zk+yh)^2-(a-1)^2k^2-(b-1)^2d^2\\
 &\qu+\tfrac{\theta}{8}(1+Z)\{(2b-1)d^2+h^2+(d+h)^2/2+2ak^2\}\\
 &\qu+\tfrac{\theta}{4}zy(d+h)k-\si(L_dzd+L_kyk)+\Pi\si^2.
\end{aligned}
\end{equation}
After subtracting the square in \eqref{eq:Ax}, we let $w=yz\si$, $U=-y^2\si$, and $V=-Z\si$.
Writing $u^2=(yu)^2+(zu)^2$ for $u=h,d,k$, we divide the variables into the two groups
\begin{align*}
 (yh,yd,zk,w)\qu \text{and} \qu (zh,zd,yk,U,V).
\end{align*}
Observe that $yzhk$, for instance, can be written as either $(yh)(zk)$ or $(zh)(yk)$.
More generally, for $u=h,d$, we have
\begin{align*}
 (yu)(zk)&=(zu)(yk), & (yu)w&=-(zu)U,\\
 (zk)w&=-(yk)V, & w^2&=UV.
\end{align*}
We use these identities to complete squares in the first group, leaving a positive definite quadratic form in the second group.

For $96\cA_{\mathrm{mid}}$ and $192\cA(1)$, respectively, these sums of squares are given by
\begin{align*}
B_1&=6(yd+2zk-2w)^2+2(6yh+3zk+w)^2\\
       &+3\{y(h+d)+4zk-2w\}^2+30(yh+zk)^2,\\
 B_2&=\tfrac13\bigl[8(9yh+4zk+2w)^2+\{6y(h+d)+14zk-7w\}^2\bigr].
\end{align*}
To express the remaining terms in the second group, let $i=1,2$ and set
\begin{align*}
 H_i&=6zh+2zd+8yk+(i+1)U,\\
 D_i&=2yk+U-iV,\\
 L_i&=2(zd+i yk)+U+3V.
\end{align*}

Subtracting the square in \eqref{eq:Ax} from \eqref{major}, we obtain a quadratic polynomial in $\theta$.
For $i=1$, we add half the coefficient of $\theta$ to the constant term. Then, by the above identities, we have
\begin{align*}
 96\cA_{\mathrm{mid}}-B_1={}&\tfrac12 H_1^2+12D_1^2+12(L_1+U/8-V/3)^2\\
 &+L_1^2+\tfrac{29}{16}U^2+\tfrac53 V^2.
\end{align*}
For instance, the terms involving $hk$ on the two sides agree since
\begin{align*}
 96(2+\tfrac18)yzhk-(72+24+60)(yh)(zk)
 =48(zh)(yk),
\end{align*}
where the term on the right hand side comes from $H_1^2/2$.

For $i=2$, we set $\theta=1$ after the same subtraction.
In the coordinates $H_2,D_2,L_2,U,V$, the coefficient of $UL_2$ in the remainder is six times that of $U^2$.
We therefore use the square $(U+3L_2)^2$ and obtain
\begin{equation}\label{DD}
\begin{aligned}
 12\{192\cA(1)-B_2\}
  ={}&24H_2^2+112D_2^2+95V^2+84L_2^2+27(U+3L_2)^2\\
    &-8H_2(D_2+2V)-36D_2V-20L_2(2D_2+V)\\
    &+2(U+3L_2)(6D_2+5V).
\end{aligned}
\end{equation}
To estimate \eqref{DD} from below, we regard $U+3L_2$ as one variable and apply $2|ab|\le a^2+b^2$ to each mixed term.
For instance, the terms involving $D_2$ give
\begin{align*}
 &112D_2^2-8H_2D_2-36D_2V-40L_2D_2+12(U+3L_2)D_2\\
 &\qu\ge64D_2^2-4H_2^2-18V^2-20L_2^2-6(U+3L_2)^2.
\end{align*}
Estimating the remaining mixed terms in the same way, we obtain the lower bound
\begin{align*}
 12H_2^2+64D_2^2+54V^2+54L_2^2+16(U+3L_2)^2.
\end{align*}

Suppose that either $\cA_{\mathrm{mid}}$ or $\cA(1)$ vanishes.
Then $B_i=0$ and $H_i=D_i=L_i=U=V=0$ for the corresponding $i$.
Since $\si=-U-V=0$, we have $w=0$. It follows successively from $D_i=L_i=H_i=0$ that
\begin{align*}
 yk=0,\qu zd=0,\qu \text{and} \qu zh=0.
\end{align*}
Thus $h=d=k=0$ if $yz\ne0$.
If $y=0$, then $h=d=0$ and the first square in $B_i$ gives $zk=0$.
If $z=0$, then $k=0$ and the first two squares in $B_i$ give $yh=yd=0$.
In either case $h=d=k=0$, which completes the proof of Lemma~\ref{lem:cyl}.\qed

\section*{\texorpdfstring{Statements and Declarations}{Statements and Declarations}}

\noindent\textbf{Funding.}
This work was supported by the National Research Foundation of Korea (NRF) grant funded by the Korean government (MSIT) (No.~\mbox{RS-2023-00211258}).

\smallskip
\noindent\textbf{Conflict of interest.}
The author declares no financial or non-financial conflicts of interest relevant to this work.

\smallskip
\noindent\textbf{Data availability.}
No datasets were generated or analyzed in this study.

\smallskip
\noindent\textbf{AI disclosure.}
ChatGPT and Codex (OpenAI) were used to carry out the calculations needed to implement the proof strategy outlined in the introduction.
They also assisted in revising the manuscript, checking references, and reviewing the mathematical arguments.
The author has reviewed the manuscript and takes full responsibility for its content.

\end{document}